\documentclass[10pt,reqno]{amsart}
\usepackage[letterpaper,textwidth=6.46in,textheight=9.26in,centering,headheight=15pt,headsep=19pt]{geometry}
\usepackage[T1]{fontenc}
\usepackage{lmodern,amsmath,amssymb,amsthm,mathtools,tikz}
\usetikzlibrary{arrows.meta}
\definecolor{ink}{RGB}{27,56,81}
\definecolor{sea}{RGB}{0,109,101}
\definecolor{rust}{RGB}{168,70,26}
\definecolor{mist}{RGB}{222,241,239}
\usepackage[colorlinks=true,citecolor=sea,linkcolor=ink,urlcolor=sea,pdfkeywords={Fukaya-Seidel categories, meromorphic one-forms, wrapped thimbles, Koszul duality},pdfauthor={Longfei Li},pdfsubject={Fukaya--Seidel categories for one-forms on punctured surfaces},pdftitle={Wrapped Thimbles and Koszul Duality for Holomorphic One-Forms}]{hyperref}
\newcommand{\R}{\mathbb R}
\newcommand{\C}{\mathbb C}
\newcommand{\Z}{\mathbb Z}
\newcommand{\kk}{\mathbf k}
\newcommand{\HH}{\mathbb H}
\newcommand{\F}{\mathcal F}

\newcommand{\U}{\mathcal U}
\newcommand{\D}{\mathcal D}
\newcommand{\M}{\mathcal M}
\newcommand{\op}{\operatorname}
\newcommand{\im}{\op{Im}}
\newcommand{\re}{\op{Re}}
\newcommand{\Hom}{\op{Hom}}
\newcommand{\arxiv}[1]{\href{https://arxiv.org/abs/#1}{arXiv:#1}}
\newtheorem{theorem}{Theorem}[section]
\newtheorem{proposition}[theorem]{Proposition}
\newtheorem{lemma}[theorem]{Lemma}
\newtheorem{corollary}[theorem]{Corollary}
\theoremstyle{definition}
\newtheorem{definition}[theorem]{Definition}
\newtheorem{remark}[theorem]{Remark}
\newtheorem*{main}{Theorem~A}
\newtheorem*{mainb}{Theorem~B}
\newtheorem*{mainc}{Theorem~C}
\newtheorem*{maind}{Theorem~D}
\newcommand{\V}{\mathcal V}
\numberwithin{equation}{section}
\newcommand{\HW}{\operatorname{HW}}
\newcommand{\HF}{\mathrm{HF}}
\newcommand{\Ext}{\operatorname{Ext}}
\newcommand{\W}{\mathcal W}
\newcommand{\LL}{\mathcal L}
\newcommand{\K}{\mathcal K}
\newcommand{\eps}{\varepsilon}

\newcommand{\Jac}{\operatorname{Jac}}
\newcommand{\Per}{\operatorname{Per}}
\newcommand{\rank}{\operatorname{rank}}
\newcommand{\Q}{\mathbb Q}

\newtheorem*{maine}{Theorem~E}
\newcommand{\RHom}{\operatorname{RHom}}
\newcommand{\wt}{\operatorname{wt}}

\title[Wrapped Thimbles and Koszul Duality]{Wrapped Thimbles and Koszul Duality\\ for Holomorphic One-Forms}
\author{Longfei Li}
\date{December 2026}
\hypersetup{bookmarksdepth=2,bookmarksopen=false}
\newcommand{\prooflink}[2]{\hyperref[#2]{Theorem~#1}}
\newcommand{\dd}{\mathrm d}
\begin{document}
\begin{abstract}
We study Fukaya--Seidel theory for meromorphic one-forms with simple
zeros, simple poles and real relative periods on compact Riemann
surfaces. We construct a directed model on the period cover by broken
descending trajectories with clockwise turns, allowing dense period
groups. Its direct-sum orbit is the wrapped endomorphism algebra $A$
of the inward thimbles.
The inward and outward thimbles realize Koszul duality on the period
cover. After descent, the reverse Yoneda map induces the proper dense
inclusion $A\hookrightarrow\widehat A$ into the energy completion.
We explain this asymmetry through the bar construction.
Finally, we prove that the filtered algebra $A/J^3$, where $J$ is
the arrow ideal, determines the surface and the one-form up to
isomorphism. 
\end{abstract}
\maketitle
\tableofcontents

\section{Introduction}\label{intro}

The classical Fukaya--Seidel category is associated with a
holomorphic function $W:X\to\C$ on a K\"ahler manifold.
Replacing $\dd W$ by a closed holomorphic one-form $\alpha$ on $X$
leads to a generalization in which the potential is allowed to be
multivalued. In \cite[Appendix B.1, Problem B.2]{DR}, Doan and
Rezchikov ask for a construction of the Fukaya--Seidel category of
such a one-form, both by symplectic methods and by complex Morse
theory. In this paper we study the symplectic construction for
punctured Riemann surfaces with real relative periods. The complex
Morse-theoretic approach is developed in the companion paper
\cite{CM}.

One source of examples is given by holomorphic Lefschetz fibrations
$f:X\to Y$ over a Riemann surface $Y$, where a distinguished system
of paths determines vanishing cycles in a common regular fiber
\cite[Part III]{Sei08}, \cite[\S\S5.1--5.2]{KS17}.
Given a nowhere vanishing holomorphic one-form $\eta$ on $Y$, put
$\alpha=f^*\eta$. The central charge of a path $\gamma$ between
critical points is
\[
    Z_\gamma=\int_\gamma\alpha=\int_{f\circ\gamma}\eta.
\]
For $Y=\C$ and $\eta=\dd z$, this is the difference of the
corresponding critical values. In general, the central charge
depends on the relative homology class of $\gamma$ and may be
nonzero even for a loop. Passing to the period cover
$\pi:\widehat X\to X$, we obtain a single-valued potential $W$
satisfying $\dd W=\pi^*\alpha$.

A fundamental difficulty in relating vanishing cycles to gradient
trajectories arises when several critical values are collinear
\cite[\S2.2]{DR}. A gradient trajectory of fixed phase projects
under $W$ to a straight segment, whereas a vanishing path may pass
around intermediate critical values. This difficulty is particularly
pronounced in our setting, where all critical values lie on the
real line and may form a dense subset of it.

We show that transport in the upper half-plane determines a
continuation rule for broken gradient trajectories. The resulting
chains describe the morphisms of a directed Fukaya--Seidel model
on the period cover and admit a geometric realization by wrapped
thimbles downstairs. We further establish a Koszul duality between
the two families of thimbles, study its behavior under descent, and
recover the Riemann surface and the one-form from a finite-dimensional
quotient of the filtered trajectory algebra.

We begin with the simplest example illustrating the continuation
rule and the appearance of completion in Koszul duality.

\subsection{The pair of pants}\label{sec:pants}
Consider
\begin{equation}\label{pants}
 X=\C\setminus\{-1,1\},\qquad f(z)=1-z^2,\qquad
 \alpha=\frac{1}{2\pi i}\frac{\dd f}{f}.
\end{equation}
The only zero of $\alpha$ is $z=0$. A positive loop around either finite puncture has period one. On the period cover, $e^{2\pi iW}=1-z^2$ and the critical values of $W$ are the integers. The closures of the two sheets over the upper half-plane meet at every integer. For vanishing paths in this half-plane the vanishing cycles at $0$ and $-2$ share two points in a reference fiber. Thus the directed morphism space has rank two.

Since $\im W$ is constant along the gradient flow of $\re W$, a descending trajectory from the lift at $0$ to the lift at $-2$ would have to meet the fiber over $-1$. Its unique point is critical and can be reached only in infinite time. Hence every trajectory chain between the two lifts breaks at $-1$. There are two elementary trajectories over each of the intervals $[-1,0]$ and $[-2,-1]$. Of the four possible concatenations, precisely the two that follow the boundary of a single upper sheet give the generators of the directed morphism space.

\begin{figure}[ht]
\centering
\begin{tikzpicture}[>=Stealth,scale=.95]
\foreach \u/\v/\j in {0/3.55/0,3.55/7.1/1}{
 \draw[sea,very thick,->] (\u+.15,.08) to[bend left=30] node[above] {$x_{\j}$} (\v-.15,.08);
 \draw[rust,very thick,->] (\u+.15,-.08) to[bend right=30] node[below] {$y_{\j}$} (\v-.15,-.08);
}
\foreach \x/\lab in {0/0,3.55/{-1},7.1/{-2}}{
 \node[circle,fill=white,draw=ink,inner sep=2.8pt] at (\x,0) {$\lab$};
}
\draw[gray!45] (8,-.9)--(8,.9);
\node[align=left,anchor=west] at (8.25,.42) {$\color{sea}x_1x_0\ne0\quad\color{rust}y_1y_0\ne0$};
\node[align=left,anchor=west] at (8.25,-.42) {$x_1y_0=y_1x_0=0$};
\end{tikzpicture}
\caption{Three consecutive lifts of a single zero, in the direction of the flow. The upper and lower arrows distinguish the two sheet labels for the same choice of half-plane.}
\label{fig:first}
\end{figure}
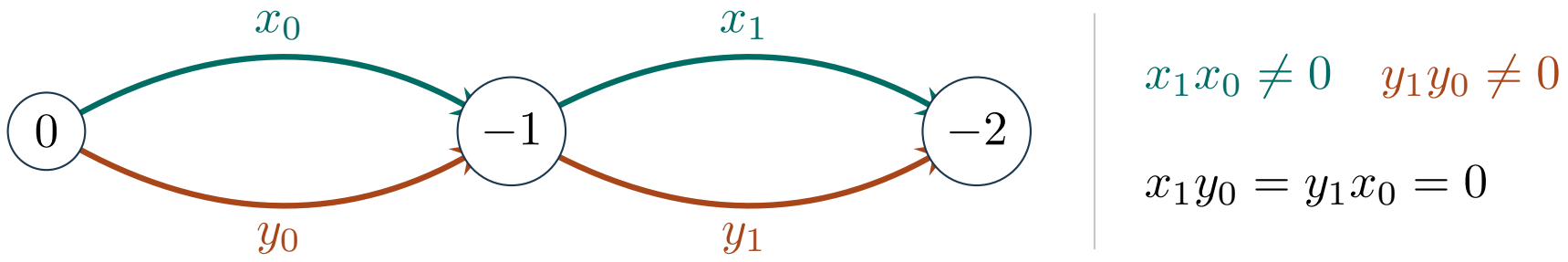

On $X$ the real interval $L=(-1,1)$ is a radial thimble for $f$. Denote the first positive windings at its two ends by $x$ and $y$. The wrapped algebra of this arc is the familiar pair-of-pants algebra \cite[(3.1)--(3.2)]{Au}
\[
                   \HW^*(L,L)\cong\kk[x,y]/(xy).
\]
The two nonzero products in Figure~\ref{fig:first} correspond to $x^2$ and $y^2$. In each case both factors wind about the same end. In a local complex coordinate at the intervening zero this condition is equivalent to a clockwise turn of the velocity through a right angle.

The lift of $x^m$ from $0$ ends at $-m$. An endomorphism in the direct-sum orbit involves only finitely many such lifts. In the double Koszul dual a single degree-zero cochain can represent $\sum_{m\ge1}x^m$. Theorem~D explains the appearance of this series.

\subsection{Solitons and real relative periods}\label{sec:relative}
In the algebra of the infrared of Gaiotto, Moore and Witten \cite{GMW}, solitons connect ordered pairs of vacua and half-plane webs give operations on branes. Kapranov, Kontsevich and Soibelman describe the corresponding homotopy algebras by secondary polytopes \cite{KKS}. In their proposed Fukaya--Seidel realization, instanton counts determine a Maurer--Cartan element which deforms the directed algebra \cite[Conjecture 14.10]{KKS}. For the relation with rectilinear transport see \cite[\S4.3]{KSS}.

The construction for elliptic curve-valued potentials in \cite[\S9.2]{Li} uses a lift of the critical values and a choice of sectors. A basic example for the present paper is the cylinder
\begin{equation}\label{data}
            Y=\C^*,\qquad \eta=\frac{\dd z}{2\pi i z},
       \qquad \alpha=\frac{1}{2\pi i}\frac{\dd f}{f},
\end{equation}
where $f$ is finite and proper with simple ramification and all branch values on the unit circle. Normalize $W$ by $\exp(2\pi iW)=f$. Since $\im W=-(2\pi)^{-1}\log|f|$, the critical values of $W$ lie on the real line. Thus the general position assumption of \cite[\S2.2]{KSS}, \cite[\S3.8]{KS25} fails as soon as there are three distinct values.

Khan and Moore \cite[\S\S3--4]{KM} study solitons from a vacuum to itself and propose passing to a cover, perturbing the critical values, and taking the deck orbit of the resulting web category. We keep the critical values collinear. At each break there are two outgoing trajectories of the same phase. Transport in the upper half-plane selects one of them. This half-plane specifies a side for continuation past a critical value and plays a different role from the half-plane of central charges in the web formalism.

The construction only requires a one-form. Let $\overline X$ be a compact connected Riemann surface and let $\alpha$ be a meromorphic one-form on $\overline X$ with simple zeros and simple poles. We assume that the zero set $Z$ and the pole set $P$ are both nonempty. Put $X=\overline X\setminus P$ and denote its complex structure by $I$. We assume that the relative periods are real, i.e.,
\begin{equation}\label{relative}
          \int_c\alpha\in\R\qquad(c\in H_1(X,Z;\Z)).
\end{equation}
On the period cover $\pi:\widehat X\to X$ write $\dd W=\pi^*\alpha$ and $W=F+ih$. The height $h$ descends to $X$ and is constant on $Z$. We normalize this constant to zero. The group $\Gamma=\Per(\alpha)\subset\R$ of absolute periods acts as a discrete group, even when its image in $\R$ is dense. We index the deck transformations by $W(D_\gamma v)=W(v)-\gamma$.

For example, take
\begin{equation}\label{example}
 X=\C\setminus\{0,1\},\qquad
 \alpha_{a,b}=\frac{1}{2\pi i}
 \left(a\frac{\dd z}{z}+b\frac{\dd z}{z-1}\right),\qquad a,b>0 .
\end{equation}
The only zero is $a/(a+b)$. For $a=1$ and $b=\sqrt2$ the critical values are dense in $\R$, yet only two elementary trajectories descend from a given lift. Their lengths are $1$ and $\sqrt2$.
The separation needed here holds on each sheet over the upper half-plane. Consecutive zeros on its boundary are separated by at least the shortest edge length of the critical graph. This bound allows us to realize any prescribed finite diagram of lifts in a logarithmic model, even when no disk isolates its critical values (Proposition~\ref{approx}).

Write $Z=\{c_1,\ldots,c_M\}$, where $M=|Z|$. In a primitive coordinate, the two vertical rays going upwards from $c_i$ form the \emph{inward thimble} $L_i$, and the two rays going downwards form the \emph{outward thimble} $K_i$. We call the ends with $h\to+\infty$ inner and those with $h\to-\infty$ outer, in agreement with \eqref{data}. An intersection of a half of an arc with a far cross section of its end is called a \emph{foot}. The two feet of an arc can lie on the same circle.

An elementary arrow from $i$ to $j$ is a nonconstant trajectory of $-(\re\alpha)^\sharp$ from $c_i$ to $c_j$, up to time translation, for a smooth Hermitian metric. Loops are allowed. A chain of arrows is permitted if at every intermediate zero the incoming and outgoing velocity rays satisfy
\begin{equation}\label{turn}
                          v_{\rm out}=-I v_{\rm in}.
\end{equation}
The rays are oriented by increasing flow time. Let $Q$ be the resulting quiver of elementary arrows. Define $A=A_+(\alpha)$ to be its path algebra over $\kk$ modulo the length-two paths failing \eqref{turn}. We write $ba$ for the path traversing $a$ and then $b$. Let $A^-=A_+(-\alpha)$. Replacing $\alpha$ by $-\alpha$ exchanges the two families of arcs.

\subsection{Main results}
We work over a field $\kk$ of characteristic zero. The trajectory, reconstruction and bar calculations work over any field. For the wrapped categories we use the signed grading convention of Section~\ref{sec:sign}. A primitive generator of a Floer line is the image of an integral generator. Our duality statements concern the small categories before passage to twisted complexes and direct summands.

To each critical lift $v$ we associate the pair $P_v$ of incident upper sheets, or equivalently the two points obtained by transport to a common fiber over the upper half-plane. Write $\U=\F_+(\alpha)$ for the directed category of these pairs. A set of lifts is \emph{convex} if it contains every vertex of every directed elementary walk between its members, including walks with a forbidden turn.

\begin{main}
The category $\U$ is isomorphic, equivariantly for the deck group $\Gamma$, to the category of permitted trajectory chains between critical lifts. Every finite set of lifts has finite convex hull. Its full subcategory occurs as a full subcategory of the directed vanishing cycles on a finite block for a logarithmic differential of the form \eqref{data}.

The direct-sum orbit $\U_\oplus$ is $A$. The full wrapped subcategory on the $L_i$ has a strictly unital minimal model $A$ in degree zero. After choosing primitive generators of the elementary lines, permitted chains correspond to positive boundary paths between feet. The energy of a chain $\gamma$ is the drop of $F$ along a lift of the chain, namely
\[
                       \ell(\gamma)=-\int_\gamma\re\alpha .
\]
Separating these morphisms by their endpoint lifts recovers $\U$.
\end{main}

Let $\mathcal J$ be the ideal of strictly directed morphisms in $\U$. The quotient $\mathcal J/\mathcal J^2$ records the unbroken trajectories. The quotients $\mathcal J^n/\mathcal J^{n+1}$ record the number of elementary factors (Corollary~\ref{radical}). We use this number as a second grading, write $A_n$ for its homogeneous components and put $E=A_0$. Let $S_i$ be the right augmentation module at $i$.

Each outward thimble $K_i$ meets $L_i$ once and misses the other inward thimbles. Its Floer groups against the $L_j$ thus have the dimensions of a vertex simple. To identify the maps between these modules we count polygons with boundary on both families. Grade $K_i$ so that the intersection from $L_i$ to $K_i$ has degree zero. For this common line field the elementary outward arrows have cohomological degree one.

\begin{mainb}
With the arrow grading, $A$ is Koszul with quadratic dual $A^-$. The full wrapped subcategory on the $K_i$ has a formal model $B^-$ given by $A^-$ with arrows in cohomological degree one. The restricted right Yoneda functor on the $L_i$ sends $K_i$ to $S_i$ and induces isomorphisms
\begin{equation}\label{yiso}
       \HW^n(K_i,K_j)\xrightarrow{\ \sim\ }\Ext_A^n(S_i,S_j)
             \qquad(n\in\Z).
\end{equation}
On elementary generators this is the pairing with the reversed trajectory, up to signs of the bases.
\end{mainb}

Theorem~B identifies the map in \eqref{yiso} on individual generators. Let $p_i:L_i\to K_i$ be the intersection generator. For elementary arrows $a:L_j\to L_i$ and $b:K_i\to K_j$ the products $p_i a$ and $b p_i$ vanish. In the mixed minimal model $\mu_3(b,p_i,a)$ is $\pm p_j$ if $b$ reverses $a$ and vanishes otherwise. A single quadrilateral gives the nonzero coefficient. Moving the output to the opposite corner computes the reverse pairing.

We next restrict the Yoneda functor to the outward thimbles. Set $J=\bigoplus_{n>0}A_n$, the ideal of nonempty paths. Write $T_i$ for the module on the $K_j$ represented by $L_i$ after restriction, and $T=\bigoplus_i T_i$. The module $T_i$ is the vertex simple in degree one. We take ordinary derived Hom of right dg modules, with no internal degree constraint on cochains.

\begin{mainc}
The algebra $H^*\RHom_{B^-}(T,T)$ is concentrated in degree zero and is isomorphic to
\[
          \widehat A=\varprojlim_N A/J^N=\prod_{n\ge0} A_n .
\]
In a minimal model preserving the edge counts of Section~\ref{sec:weights}, the reverse restricted Yoneda map is the finite-sum inclusion $A\hookrightarrow\widehat A$ up to multiplying each elementary arrow by a sign. Its image is dense and proper. The filtrations by arrow count and by energy define the same completion.
\end{mainc}

For \eqref{pants}, the three algebras in order are
\[
  \kk[x,y]/(xy),\qquad
  \kk\langle\bar x,\bar y\rangle/(\bar x^2,\bar y^2),\qquad
  \kk[[x,y]]/(xy).
\]
In the cubic cover of Section~\ref{sec:cubic}, two paths project to the same clockwise circuit. One passes through a regular point over the intermediate branch value and the other breaks at a zero. Their periods agree. To exclude decomposable terms in the image of an elementary arrow in Theorem~C, we grade the mixed operations by the signed number of traversals of each edge.

Theorem~D compares the two orders of taking the direct-sum orbit and forming the Koszul dual.

Write $\U=\F_+(\alpha)$ and $\V=\F_+(-\alpha)^{\rm len}$, graded in the latter case by arrow count. Both have the critical lifts as objects, with primitive $-W$ for $\V$. Let $\D_h(\mathcal C)$ denote the normalized bar model for the dg category of derived maps between right vertex simples placed in degree $h$. The subscripts $\oplus$ and $\Pi$ denote direct sums and degreewise products over deck translates, respectively.

\begin{maind}
The mixed minimal model admits an algebraic lift to the period cover. Its two restricted Yoneda functors give deck-equivariant $A_\infty$ quasi-equivalences
\[
            \V\xrightarrow{\ \sim\ }\D_0(\U),
        \qquad
            \U\xrightarrow{\ \sim\ }\D_1(\V).
\]
They restrict to the corresponding quasi-equivalences on every finite convex set of lifts. For $(\mathcal C,h)=(\U,0)$ and $(\V,1)$ the orbit comparison is
\[
  (\D_h(\mathcal C))_\oplus\ \lhook\joinrel\longrightarrow\
  \D_h(\mathcal C_\oplus)\ \cong\ (\D_h(\mathcal C))_\Pi .
\]
The first map is a quasi-equivalence for $\mathcal C=\U$. For $\mathcal C=\V$ it induces $A\hookrightarrow\widehat A$ on cohomology in the path coordinates of the bar projections. The two downstairs Yoneda functors factor through these comparisons.
\end{maind}

Fixing both endpoint lifts fixes the energy of a bar word. In the orbit a functional on the bar resolution can have infinite support over terminal lifts. In $\D_0(\U)$ each word surviving in degree $n$ has $n$ arrows, so only finitely many translates contribute. In $\D_1(\V)$ all surviving words have degree zero. This is where the series in Section~\ref{sec:pants} enters.

On each finite convex set $I$ the first functor induces $\operatorname{Perf}(\V_I)\simeq\operatorname{Perf}(\U_I)$. On the full cover the vertex simples on either side cease to be perfect (Corollary~\ref{windowperf}). Downstairs, each $S_i$ has infinite projective dimension. Consequently no $K_i$ belongs to the split-closed triangulated subcategory generated by the inward thimbles $L_j$ (Remark~\ref{nongeneration}).

The grading on $\V$ can always be realized by grading the two points of each reversed vanishing cycle separately. Theorem~\ref{height} gives a criterion in terms of graph cycles for realizing it by shifts of whole objects. Such shifts exist for the double covers in Section~\ref{sec:examples} and are impossible in odd degree in the normalized logarithmic case.

Finally we recover the differential from a finite quotient of the orbit algebra. Equip $A$ with the decreasing filtration $F^{\ge t}$ spanned by paths of energy at least $t$, assigning energy zero to the vertex identities. We retain the real indices of the filtration. The energy here is the drop of the primitive along a trajectory, with no identification with Hamiltonian chord actions.

\begin{maine}
The isomorphism class of $(\overline X,\alpha)$ is determined by the filtered unital algebra $B=A/J^3$, with no specified idempotents, path basis or splitting of the filtration. If $M=|Z|$, then $\dim B=5M$. The same invariant is obtained by quotienting the energy completion by the cube of its Jacobson radical.

For $\alpha=(2\pi i)^{-1}\dd \log f$ with $f:X\to\C^*$ finite proper and all branch values on the unit circle, this determines $f$ up to biholomorphism of the source and rotation of the target. In general $A/J^2$ with its energy filtration does not suffice.
\end{maine}

Multiplication separates elementary lines even when their endpoints and charges coincide. For $R=\Jac(B)$, a nonzero $v\in R/R^2$ spans such a line precisely when the map
\[
                 R/R^2\longrightarrow R^2,\qquad w\longmapsto wv
\]
has rank one. The filtration gives the length of the corresponding arrow, and multiplication gives its unique permitted successor. This last step accounts for the sharpness in \eqref{pants}. The forms $\alpha$ and $-\alpha$ give isomorphic filtered quotients modulo $J^2$, but have different permitted successors (Section~\ref{sec:sharp}).

\subsection{Related work}
\emph{Wrapped thimbles.}
We use positive wrapping and localization as in \cite[\S3]{GPS}. The description of products by boundary paths has precedents in the study of punctured surfaces \cite{AAEKO,Au,Boc} and in the topological model of Haiden, Katzarkov and Kontsevich \cite[\S3.3]{HKK}. In Theorem~A, fixing the initial lift identifies each positive boundary path with a chain on one upper sheet. The terminal lift specifies the summand in the orbit morphism space.

Aganagic \cite[\S\S5.4, 5.6]{Ag} relates opposite thimbles to projective and simple modules by Yoneda functors and computes both thimble algebras on a punctured cylinder. Take the punctures $a_i$ in \cite[\S5.6]{Ag} to be the $m$-th roots of unity and set $\lambda_0=1$, $\lambda_1=m-p$, $0<p<m$. Her potential $W_{\rm Ag}$ gives
\[
      \alpha=-\frac{\dd W_{\rm Ag}}{2\pi i}
        =\frac{1}{2\pi i}\left(p\,\frac{\dd z}{z}-\frac{\dd(z^m-1)}{z^m-1}\right).
\]
The zeros satisfy $z^m=-p/(m-p)$, so $\re W_{\rm Ag}$ is constant there and \eqref{relative} holds. The periods generate $\Z+p\Z$, which is dense for irrational $p$. Since $h$ differs from $\re W_{\rm Ag}/(2\pi)$ by a constant, the inner ends are $0$ and $\infty$ and the outer ends are the $a_i$, in agreement with the two families of thimbles in \cite[\S5.6.1]{Ag}.

The distinction between gradings is important here. Aganagic keeps the equivariant degrees of morphisms. In Theorems~C and~D we take ordinary derived Hom after passing to the direct-sum orbit. A single cochain can then pair with paths of arbitrarily many different periods.

\emph{Geometric Koszul duality.}
For tame Landau--Ginzburg models Wang \cite[Theorems 1.9(1) and 8.3]{Wan} uses the mixed bimodule of stable and unstable thimbles to obtain a cohomologically fully faithful functor into modules. For a single Morse vacuum and one period, Khan and Moore \cite[Theorem 6.1]{KM} prove Koszul duality for the web algebras of opposite half-planes with the perturbation of \cite[(6.11)]{KM}. In \cite[Appendix D]{KM} they propose a cobar description for several vacua and discuss its extension to infinitely many lifts. 
Our construction works in arbitrary genus under the hypotheses of Section~\ref{sec:relative}. We compute both restricted Yoneda maps on the period cover, compatibly with restriction to every finite convex set of lifts. The boundary class of the mixed quadrilateral distinguishes parallel arrows even when their periods agree.

The quivers are locally gentle. Linear resolutions and the complementary relations of the quadratic dual are described in \cite[Proposition 3.4]{BH} and \cite[Proposition 4.5]{PPP}. For the surface interpretation in the homologically smooth case see \cite[Theorem 3.2.2]{LP} and \cite{LQZ}. In our case both the permitted and the forbidden successor rules permute the arrows. Each algebra therefore has cycles of both kinds and is neither proper nor homologically smooth \cite[Lemma 3.1.3]{LP}.

\emph{Completion and descent.}
Completion in double Koszul duality occurs in Floer theory \cite[p.~36]{EL}. For a finite-dimensional graded gentle algebra, Opper, Plamondon and Schroll identify the derived endomorphism algebra of the simples with the graded arrow-adic completion of the quadratic dual \cite[Appendix C, proof of Theorem C.1, Step 1]{OPS}. Booth, Goodbody and Opper relate dual arc systems to derived completion \cite[Propositions 9.3.1 and 9.3.3]{BGO}.

One can organize Morse trajectories by their deck translates \cite{Ran}. For a single automorphism, the completed orbit category of N\'ajera Ch\'avez uses a product over its iterates \cite[\S4, (4.1)]{NC}. In Theorem~D the product arises by grouping bar cochains according to their terminal lift. Both Yoneda maps are quasi-equivalences on the cover. The comparison of cochains shows that the first map remains a quasi-equivalence after descent. The reverse map induces the inclusion $A\hookrightarrow\widehat A$ on cohomology. From a fixed lift, bar words of bounded energy reach only finitely many terminal lifts, even for dense $\Gamma$.

\emph{Reconstruction.}
By Lemma~\ref{graph}, $\alpha^2$ is a Strebel differential with critical graph $G$. The classical correspondence recovers $(\overline X,\alpha^2)$ from the metric ribbon graph \cite[Theorems 4.2 and 5.1]{MP}. The descending orientation of one edge selects the square root with negative integral along that edge. Related reconstructions occur for Hurwitz covers \cite[Proposition 3.7]{Joh} and for differentials with a single zero and real periods \cite[Lemma 8.1]{ACD}. Theorem~E recovers the oriented metric ribbon graph itself, including its cyclic orders, from the filtered algebra $A/J^3$ without a choice of arrow basis.

\subsection{Structure of the paper}
The paper is organized as follows.
In Section~\ref{sec:graph}, we describe the decomposition of the
surface into a critical graph and flat half-infinite cylinders.
We derive the clockwise continuation rule and show that the
resulting directed graph, together with its edge lengths and
matching at each vertex, determines the surface and the one-form.
In Section~\ref{sec:directed}, we construct the directed category
on the period cover and identify its morphisms with permitted
chains of gradient trajectories. We also establish the finite
logarithmic approximation in Theorem~A, including the case of
dense periods.

In Section~\ref{sec:recon}, we prove \prooflink{E}{finishE} by
recovering the critical graph and its metric data from the
filtered algebra $A/J^3$. In Section~\ref{sec:spine}, we compute
the wrapped Floer products of the inward thimbles and identify
the resulting algebra with the direct-sum orbit of the directed
category, completing the proof of \prooflink{A}{finishA}.

In Section~\ref{sec:dual}, we study the effect of replacing
$\alpha$ by $-\alpha$. By counting mixed quadrilaterals with
boundary on both families of thimbles, we identify the two
restricted Yoneda maps and prove \prooflink{B}{finishB} and
\prooflink{C}{finishC}. Finally, in Section~\ref{sec:deck},
we establish the deck-equivariant Koszul duality on the period
cover and analyze its behavior under passage to the orbit.
The comparison between direct sums and products in the bar
construction explains the appearance of completion and yields
\prooflink{D}{finishD}. We conclude with a discussion of
gradings and the relation to the one-form problem of
\cite{DR}.

\section{The critical graph and its cylinders}\label{sec:graph}

We use a primitive $w=x+iy$ of $\alpha$ with $y=h$. Along an oriented edge the coordinate $x$ decreases. Its length is the decrease of $x$. Primitive coordinates differ by real translations.
\begin{lemma}\label{graph}
The level $G=h^{-1}(0)$ is a finite connected graph with vertices $Z$. Each vertex has two incoming and two outgoing germs, in alternating cyclic order. The components of $X\setminus G$ are flat half-infinite cylinders, one per puncture. The surface retracts onto $G$.
\end{lemma}
\begin{proof}
Around a pole with nonzero real period $p$ there is a local coordinate $z$ with $\alpha=p\,\dd z/(2\pi i z)$. Indeed the holomorphic part of a primitive can be absorbed by multiplying the coordinate by a holomorphic unit. Hence $h$ is proper, and near each end it tends to one of the two infinities. Away from $Z$ the primitive coordinate $w=x+iy$ gives $\alpha=\dd w$ and $h=y$. Near a zero it has the form $w=s+\zeta^2$ with $s$ real. Thus the compact critical level consists of finitely many regular arcs and four-valent vertices, with possible regular circle components at this stage. Finiteness follows by a finite cover by submersion charts and the finitely many zero charts.

On $h>0$ the vector field specified by $\alpha(V)=i$ transports any positive level to any other positive level. Properness ensures existence between these levels. In primitive coordinates the transport is vertical translation, so each component is a product of a flat circle with $(0,\infty)$. The negative side is the same. The product parametrizations extend continuously to height zero. Indeed on a compact truncation the path metric of $|\alpha|$ is complete, with a cone of angle $4\pi$ at each zero. Each vertical segment has length equal to its change in height. The maps at height $\pm t$ therefore converge uniformly as $t\downarrow0$. The local extensions are the regular inverses and the continuous inverse square roots on the two sides. They can identify distinct boundary points at a zero. Equivalently, the surface is obtained from the closed half-cylinders by identifying their boundary intervals along $G$. Indeed on every compact truncation the quotient is compact and the induced continuous bijection onto the truncated surface is a homeomorphism. Scaling the heights to zero now gives a deformation retraction onto $G$. Connectedness excludes an extra circle component, since $Z\ne\varnothing$.
\end{proof}

Away from a zero write the Hermitian metric as $\rho^2|\dd w|^2$. The negative gradient equation reads $\dot x=-\rho^{-2}$ and $\dot y=0$. Any trajectory between zeros lies over the real line. At a zero with local primitive $w=b+\zeta^2$, $\zeta=u+iv$, the two equations become
\[
                    \dot u=-2u/\lambda^2,\qquad
                    \dot v=2v/\lambda^2
\]
for the metric $\lambda^2|\dd \zeta|^2$. An incident ray reaches the origin only at infinite time. An elementary interval has a unique gradient parametrization up to translation by integration of the scalar equation.

Consequently the elementary arrows of $Q$ are precisely the edges of $G$ with the indicated orientation. We use $G$ also for the geometric realization of $Q$ and write $\ell_a=\ell(a)$ for the length of an edge. In the chart $W=b+\zeta^2$, the positive real square root continues to the positive imaginary square root along an upper semicircle in the $W$-plane. The incoming and outgoing velocities have directions $-1$ and $i$, respectively. Changing both signs gives the other upper continuation. This proves the clockwise rule \eqref{turn}. The lower continuation has the opposite turn.
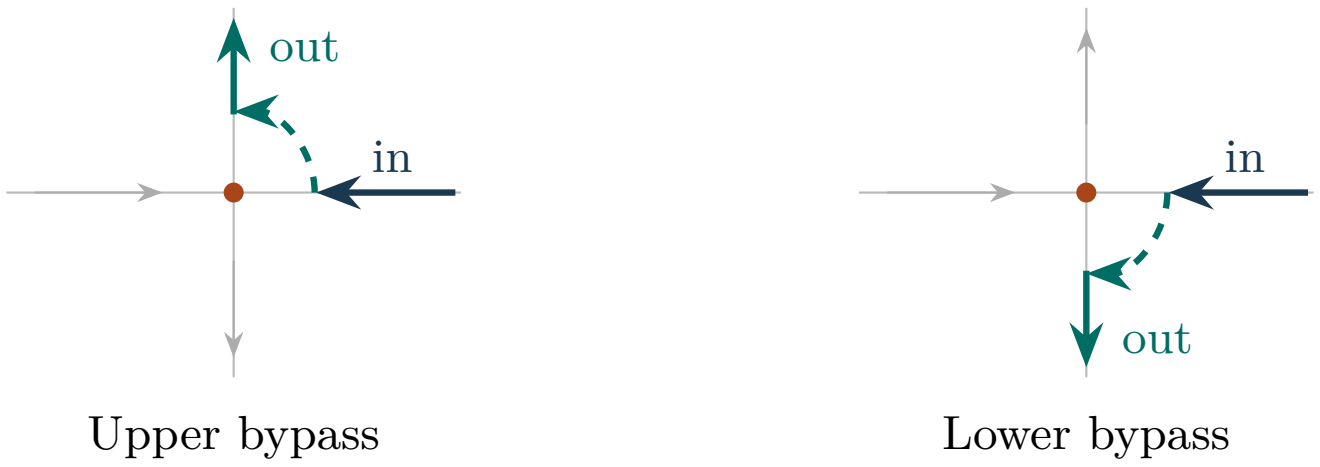
\begin{figure}[ht]
\centering
\begin{tikzpicture}[scale=.94,>=Stealth]
\foreach \x/\sg/\lab in {0/1/{Upper bypass},6/-1/{Lower bypass}}{
\begin{scope}[xshift=\x cm]
\draw[gray!55](-1.6,0)--(1.6,0) (0,-1.3)--(0,1.3);
\draw[ink,very thick,->](1.56,0)--(.58,0);
\draw[sea,very thick,->](0,.55*\sg)--(0,1.23*\sg);
\draw[sea,very thick,dashed,->] (.57,0) arc[start angle=0,end angle=90*\sg,radius=.57];
\draw[gray!65,->](-1.4,0)--(-.5,0);
\draw[gray!65,->](0,-.48*\sg)--(0,-1.16*\sg);
\fill[rust](0,0) circle(2pt);
\node[anchor=west,ink] at (.84,.25){\small in};
\node[anchor=west,sea] at (.12,1.03*\sg){\small out};
\node at (0,-1.72){\small\lab};
\end{scope}}
\end{tikzpicture}
\caption{The two choices in the $\zeta$-plane. The dashed paths describe the sheet continuation. The solid rays describe the limiting trajectories.}
\label{fig:turn}
\end{figure}

At each vertex let $\sigma$ match each incoming germ with its permitted outgoing germ. The complementary matching is denoted by $\tau$. Both define permutations of the edge set. Their cycles are the boundary circles of the positive and negative cylinders, respectively, traced in the direction of decreasing $x$ on both sides.

In \eqref{example} the periods at the three punctures are $a,b,-a-b$. The positive cylinders have circumferences $a,b$, and the negative cylinder has circumference $a+b$. There is one vertex and there are two loops $x,y$ of energies $a,b$. Each positive cylinder must contain at least one edge, so the permitted pairs are $x^2,y^2$. Thus $\sigma$ fixes both edges, whereas $\tau$ exchanges them.

Conversely, the directed graph, the matching $\sigma$ and the lengths determine the cylinders and the identifications of their boundaries.
\begin{proposition}\label{glue}
Take any finite connected nonempty directed graph, with two incoming and two outgoing germs at each vertex, a bijection $\sigma$ from incoming to outgoing germs at each vertex, and a positive real length $\ell_a$ for every edge $a$. These data give exactly one pair $(\overline X,\alpha)$ satisfying \eqref{relative}, up to isomorphism respecting the data. Its group of absolute periods is generated by the signed lengths of closed walks in the graph.
\end{proposition}
\begin{proof}
For each cycle $C$ of $\sigma$ take the closed upper half-cylinder with coordinate $w=x+iy$ modulo $L_C=\sum_{a\in C}\ell_a$. Divide its boundary into the prescribed intervals in order of decreasing $x$. Do the same on lower half-cylinders for the cycles of $\tau$. Identify the two copies of each edge by distance from its initial point. Changes of primitive coordinates across open edges are real translations, so $\dd w$ agrees. At a vertex the two matchings are complementary. The four half-disks therefore form a single angle of $4\pi$. With their primitives translated to zero at the vertex, the chart $w=\zeta^2$ gives a smooth complex surface and $\dd w=2\zeta\,\dd \zeta$. This also checks the construction at a loop, where the two germs of one edge must be distinguished.

Fill each end by a puncture coordinate $\exp(\pm2\pi i w/L_C)$, using the plus sign above and the minus sign below. The extended differential has a simple pole at each added point. Retraction gives the period assertion and \eqref{relative}. Conversely Lemma~\ref{graph} recovers exactly these cylinders with these boundary identifications. Choosing a different origin on a boundary circle just translates its cylinder. There is no remaining gluing parameter.
\end{proof}

\begin{remark}\label{log}
If $\Gamma=\delta\Z$ with $\delta>0$, the map $f=\exp(2\pi i\int\alpha/\delta)$ is single-valued up to a constant, with the modulus normalized by $h$. It extends meromorphically across the ends by the cylinder charts, since every $L_C/\delta$ is an integer. Hence $f:X\to\C^*$ is finite proper, of degree $\sum_a\ell_a/\delta$ by counting the positive cylinders. Its critical values are distinct precisely when the vertex primitives are distinct modulo $\delta$. The differential in the logarithmic normalization is $\alpha/\delta$.
\end{remark}

Conversely, if $f$ is finite proper with simple branching on the unit circle and no other branching in $\C^*$, its restriction over a sufficiently small punctured disk at either end is a disjoint union of power maps. Filling those punctures gives a compact Riemann surface. The form in \eqref{data} has simple poles at these points and satisfies \eqref{relative}. Its periods may generate a subgroup of $\Z$. When we refer to the \emph{normalized logarithmic case}, we assume that the subgroup is $\Z$ and that each branch value corresponds to one simple ramification point.

\section{The directed category on the period cover}\label{sec:directed}

A generator between two lifts can be specified either by a common upper sheet or by a chain of trajectories. We identify the two descriptions and then show how to realize a finite set of lifts by a logarithmic potential.

\subsection{Vanishing pairs and trajectory chains}
Recall that $\pi:\widehat X\to X$ is the connected cover corresponding to the kernel of the absolute period homomorphism. For a critical lift $v$ put $s(v)=F(v)$. Then $s(D_gv)=s(v)-g$ for $g\in\Gamma$. Distinct lifts give distinct objects even when their values coincide.

Each positive cylinder has core period of absolute value $L_C>0$. Its lifted components are therefore universal covers and $W$ identifies each component with the entire upper half-plane $\HH$. Call these components sheets. The vanishing pair $P_v$ at $v$ consists of the two upper sheets incident to $v$. They are distinct, since the primitive has two local inverses over the upper half-disk and is injective on each sheet. At a fixed real value each sheet has a unique boundary point. Thus if $v\ne w$ and $s(v)=s(w)$ their pairs are disjoint.

\begin{definition}\label{def:FS}
Transport the pairs to a common fiber over any point of $\HH$. Put $\U=\F_+(\alpha)$. Give each point a line in degree zero. As for the directed zero-dimensional fibers of \cite[\S2]{Sei}, take only $\kk 1_v$ on the diagonal and set, for distinct objects,
\begin{equation}\label{labels}
 \U(v,w)=
 \begin{cases}
 \displaystyle\bigoplus_{a\in P_v\cap P_w}\kk e^a_{vw},&s(v)>s(w),\\
 0,&s(v)\le s(w).
 \end{cases}
\end{equation}
For strictly decreasing values use $e^b_{wu}e^a_{vw}=\delta_{ab}e^a_{vu}$, interpreted as zero for different labels. This is composition of maps of the coefficient lines on common points, hence associative. The deck action permutes the labels. No ordering of the sheets is needed.
\end{definition}

In the normalized logarithmic case $W$ is a finite proper map by base change of $f$ along the exponential. The critical values are a finite union of translates of $\Z$. For a finite consecutive block choose a disk centered on the real line containing precisely these values of the block, a reference point at the top and disjoint straight vanishing paths to the values in decreasing order. The regular fiber is discrete and the vanishing cycles are the specified pairs. The operations on a common point are compositions of linear maps on the coefficient lines. With based lines the coefficient of a matching triangle is $+1$, over any field. Indeed all fiber polygons are constant, and higher operations vanish by degree. This gives \eqref{labels} on the block and identifies restrictions to smaller blocks by transport in $\HH$. In the dense case we use Definition~\ref{def:FS} directly. In particular we never choose a disk isolating an arbitrary finite set of critical values in a dense line.

The zero grading here is a convention on the individual coefficient lines. In particular the identification with a finite directed system uses that convention. We return to the distinction between grading each point of a vanishing pair and shifting the entire pair in Section~\ref{sec:height}.

Throughout this section put
\[
                   m=\min_{e\in G_1}\ell_e>0,
\]
where $G_1$ is the edge set of the critical graph.

\begin{lemma}\label{sol}
The category of Definition~\ref{def:FS} is the category of permitted chains on the lifted graph. Projection induces an isomorphism of its direct-sum orbit with $A$.
\end{lemma}
\begin{proof}
On sheet $a$ the ramifying boundary occurrences form the periodic list obtained by unrolling its cylinder. Consecutive occurrences are separated by at least $m$.

For $a\in P_v\cap P_w$ with $s(v)>s(w)$ follow that boundary from $v$ to $w$. The finitely many intervening occurrences give exactly the breaks, all permitted. Conversely a permitted chain stays on a single upper sheet by the turning rule. Concatenation succeeds precisely on matching sheets. Each chain on $G$ lifts uniquely after the choice of its initial lift, proving the orbit assertion.
\end{proof}

More explicitly, fix lifts $v_i$ of the zeros. For $i,j$ the direct-sum orbit has morphisms
\begin{equation}\label{orbit}
                  \bigoplus_{g\in\Gamma}\U(v_i,D_gv_j).
\end{equation}
For a component indexed by $g$ translate the next morphism by $D_g$ before composing. The isomorphism of Lemma~\ref{sol} respects this rule. We identify a category on the finite set of vertices with its algebra over the ring of vertex idempotents.

\begin{corollary}[Energy and finiteness]\label{energy}
For a trajectory chain between lifts of values $s$ and $t$ the sum of its gradient energies is $s-t$, independent of the Hermitian metric. Downstairs there are only finitely many basis paths below any prescribed energy bound. A specified pair of endpoint lifts admits at most two nonunit generators.
\end{corollary}
\begin{proof}
On an elementary trajectory $\gamma$ with time coordinate $\sigma$,
\[
  \int_{\R}\|\dot\gamma(\sigma)\|^2\,\dd \sigma
      =-\int_\gamma \re\alpha
\]
by the negative gradient equation. The endpoint limits of the primitive give the identity after summing. Each elementary length is at least $m>0$ and the graph is finite. Thus an energy bound gives only finitely many words downstairs. Formula~\eqref{labels} bounds each multiplicity upstairs by two.
\end{proof}

Let $\mathcal J$ be the ideal of strictly directed morphisms in $\U$. It vanishes on the diagonal and equals the full morphism space elsewhere. For a sheet $a$ write $B_a$ for the set of real values of the ramifying occurrences along its boundary.
\begin{corollary}\label{radical}
Let $v,w$ be lifts with values $s>t$. For each $n\ge1$ the quotient $\mathcal J^n(v,w)/\mathcal J^{n+1}(v,w)$ has a basis indexed by
\[
              a\in P_v\cap P_w,\qquad
                      \#(B_a\cap(t,s))=n-1 .
\]
In particular $\mathcal J/\mathcal J^2$ records exactly the unbroken trajectories. Under the direct-sum orbit construction these ideal powers give $J^n$.
\end{corollary}
\begin{proof}
Expand a product of $n$ strictly directed maps in the sheet bases. By \eqref{labels} a basis product survives precisely when all $n$ chosen factors carry the same sheet label $a$. This sheet is then incident to all $n+1$ objects. Thus its endpoints must have at least $n-1$ intermediate ramification values on that sheet. Conversely choosing any $n-1$ such values gives a factorization of the sheet generator. Distinct sheet generators are independent, so passage to the quotient selects equality. The description is translation equivariant, and products in the orbit lift after a choice of starting lift.
\end{proof}

\subsection{Approaching the critical line}
We now compare the generators of Definition~\ref{def:FS} with the piecewise gradient paths in the construction of Haydys \cite[(4)--(6)]{Hay}. We use the path with a single change of phase, before smoothing that change. This gives a way to detect a break by the time spent over a small disk in the base.
Fix lifts $v,w$ of values $s>t$ and choose $r\in(t,s)$ outside the countable set of critical values. Put $z_\eps=r+i\eps$ for $\eps>0$. Each $a\in P_v\cap P_w$ specifies a lift $\gamma_\eps^a$ of the two segments
\[
                         s\longrightarrow z_\eps\longrightarrow t
\]
on sheet $a$. For an oriented segment of unit direction $u\in\C$ use the flow time $\sigma$ given by
\begin{equation}\label{phaseflow}
           \dot\gamma=\nabla\re(\bar u W)(\gamma).
\end{equation}
For $u=-1$ this is the descending flow. Set time zero at the regular point over $z_\eps$. Both directions tend to $-1$ as $\eps\to0^+$. Although the change of phase tends to zero, the time spent near an intermediate ramification point can diverge.

\begin{figure}[ht]
\centering
\begin{tikzpicture}[>=Stealth,scale=1.02]
\draw[gray!55](-.6,0)--(10.6,0);
\draw[sea,very thick] (10,0)--(4.5,1.7)--(0,0);
\draw[sea,very thick,->] (8.9,.34)--(7.25,.85);
\draw[sea,very thick,->] (3.6,1.36)--(2.25,.85);
\draw[gray,dashed,->](4.5,1.52)--(4.5,.1);
\draw[ink,thick] (10,0)--(0,0);
\foreach \x in {8.5,5.85,3.25,.98}{\draw[ink,thick,->](\x+.33,0)--(\x-.33,0);}
\fill[sea] (4.5,1.7) circle (2.1pt) node[above] {$z_\eps$};
\foreach \x/\lab in {0/t,10/s}{\fill[ink] (\x,0) circle (2.3pt) node[below=2pt] {$\lab$};}
\fill[rust] (7.1,0) circle (2.8pt) node[below=2pt] {$b$};
\draw[ink,thick,fill=white] (2,0) circle (2.6pt) node[below=2pt] {$c$};
\node[below=2pt] at (4.5,0) {$r$};
\end{tikzpicture}
\caption{The two segments approach the interval from above. Both $b$ and $c$ are critical values. The chosen sheet ramifies at $b$ (filled) and passes through a regular point over $c$ (open). Only $b$ gives a break.}
\label{fig:refpoint}
\end{figure}
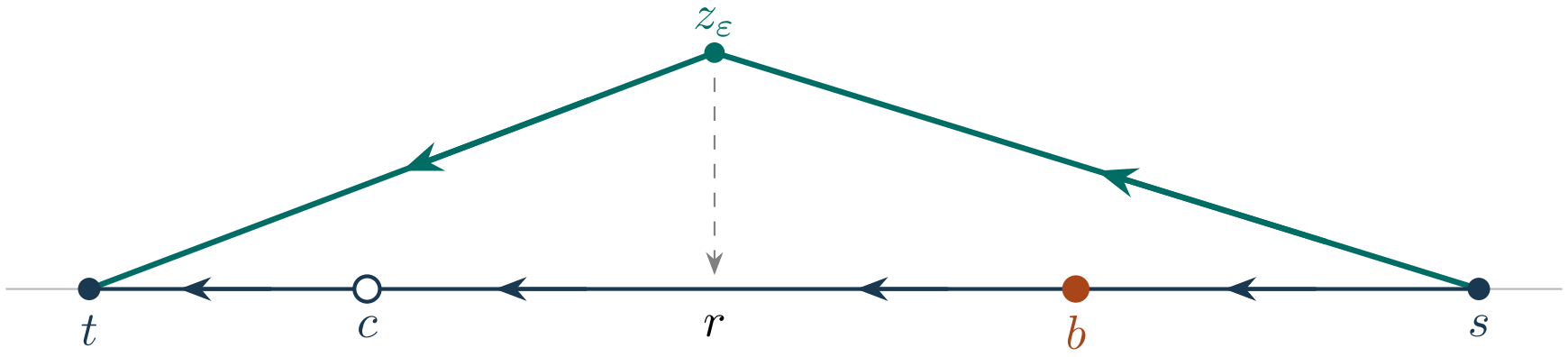

\begin{proposition}\label{refpoint}
In the decreasing coordinate $\re W$, the paths $\gamma_\eps^a$ converge uniformly as $\eps\to0^+$ to the chain of Lemma~\ref{sol} on sheet $a$, smoothly on compact subintervals away from the endpoints, the breaks and $r$.

Let $b\in(t,s)\setminus\{r\}$ and let $T_b(\eps)$ denote the time spent over $|w-b|<\delta$ in \eqref{phaseflow} for a sufficiently small fixed $\delta>0$. If $b\notin B_a$ this time is bounded. If $b\in B_a$, write $W=b+\zeta^2$ and the metric as $\rho_b(\zeta)^2|\dd \zeta|^2$ at the occurrence on this sheet. Then
\begin{equation}\label{residence}
        T_b(\eps)=\frac{\rho_b(0)^2}{2}\log(1/\eps)+O(1).
\end{equation}

\end{proposition}

\begin{proof}
In the regular coordinate $w=W$ with metric $\rho^2|\dd w|^2$, \eqref{phaseflow} reads $\dot w=u/\rho^2$. This fixes the parametrization of each segment once its time at the reference fiber is fixed. The branch on $\HH$ extends to $[t,s]$ by regular inverses and continuous square roots on closed upper half-disks. These extensions agree on overlaps. Uniform continuity on a compact strip gives uniform convergence to the trace of Lemma~\ref{sol}. Regular inverses give smooth convergence as stated.

Choose $\delta$ so that the disk avoids $s,t,r$ and the other occurrences in $B_a$, and its upper half on the chosen branch lies in one coordinate chart about the limiting point. The set $B_a$ is locally finite. Other sheets may have infinitely many critical values in the disk. Only one segment crosses it for small $\eps$. On a regular branch its metric factor is bounded and the projected length is at most $2\delta$. At a ramification point,
\[
      \dot w=\frac{4u|\zeta|^2}{\rho_b(\zeta)^2},
      \qquad \dd \sigma=\frac{\rho_b(\zeta)^2}{4|w-b|}\,|\dd w|.
\]
In particular the critical endpoints of the original segments are reached only in infinite time. Replacing $\rho_b(\zeta)^2$ by $\rho_b(0)^2$ in the time integral costs $O(1)$. Indeed the error is bounded by a constant times the integral of $|w-b|^{-1/2}|\dd w|$ along the chord, uniformly bounded by measuring distance along it from the closest point to $b$.

Let $q$ be the endpoint $s$ or $t$ on the same side of $r$ as $b$. The distance of the chord line from $b$ is
\[
    h_\eps=\frac{|q-b|\eps}{\sqrt{(q-r)^2+\eps^2}}.
\]
The integral of $|\dd w|/|w-b|$ along the chord is $2\op{arcosh}(\delta/h_\eps)=2\log(1/\eps)+O(1)$. This proves \eqref{residence}.
\end{proof}

By Corollary~\ref{radical}, if the time diverges at exactly $k$ intermediate values on the chosen sheet, the resulting generator lies in $\mathcal J^{k+1}\setminus\mathcal J^{k+2}$. In Figure~\ref{fig:first} both sheets give $k=1$. The mixed concatenations can never arise as limits, since each path uses one sheet throughout.

\subsection{Two lifts of the same interval}\label{sec:cubic}
An intermediate critical value can give a break on one sheet while the trajectory on another sheet passes through a regular point. Set
\[
         X=\C\setminus\{0,\sqrt3,-\sqrt3\},\qquad
         f(z)=(z^3-3z)/2.
\]
The zeros of $f$ are simple, and the two critical points $-1,1$ have values $1,-1$ respectively. Call their vertices $0,1$. Label the sheets inside the unit disk by the roots $-,0,+$ over the origin in the filled cover. Real continuation shows that the meeting pairs are $\{-,0\}$ and $\{0,+\}$. The inward quiver has loops $u$ at $0$ and $v$ at $1$ and arrows $a:0\to1$, $b:1\to0$. Its only permitted pairs in product notation are
\[
                       u^2,\quad v^2,\quad ba,\quad ab .
\]
Both $u$ and $ba$ have period length one and are endomorphisms of vertex $0$. In fact, start at the lift with $W=0$ and follow the real interval to $W=-1$. At the intermediate value $W=-1/2$ the two sheets in $P_0$ have different behavior. Indeed
\[
                      f(z)+1=\tfrac12(z-1)^2(z+2).
\]
The sheet labeled $-$ passes through $z=-2$ regularly, giving the loop $u$. The sheet labeled $0$ meets $z=1$, giving the break in $ba$. Thus
\[
  \Hom_{\F_+(\alpha)}(0,-1)\cong\kk u\oplus\kk ba,\qquad
  \im\big(\Hom(-\tfrac12,-1)\otimes\Hom(0,-\tfrac12)
                 \longrightarrow\Hom(0,-1)\big)=\kk ba,
\]
where we write the letters also for their lifts. Only the second summand factors through the intermediate critical lift. The two generators therefore occur in different quotients of Corollary~\ref{radical}.

For $r\ne-1/2$ in Proposition~\ref{refpoint}, the time over a small disk about $-1/2$ stays bounded on the sheet of $u$ and diverges logarithmically on that of $ba$. Thus even when the two generators have the same endpoints and the same central charge, the time estimate detects the break.

\subsection{Finite convex sets and logarithmic approximation}
Declare $v\succeq w$ if an oriented elementary walk joins $v$ to $w$, allowing any successive turns, including forbidden ones. This is a partial order because $s$ strictly decreases on every edge. A set is convex if it includes every vertex on every such walk between its members.

\begin{lemma}\label{finitewalk}
A finite set $S$ has finite convex hull. From a fixed lift there are only finitely many composable lists of nonidentity basis morphisms with total energy at most $T$, including lists with zero composite. The assertion holds also in the reverse direction.
\end{lemma}
\begin{proof}
An expanded list contains at most $\lfloor T/m\rfloor$ edges. There are two choices at each step and finitely many cuts of a finite word. The same argument uses the two incoming edges for reversed walks. The convex hull is the union of all intervals between ordered pairs of members of $S$. Indeed, a walk between vertices of two such intervals can be extended at both ends to one between members of $S$. Apply the bound to the range of $s$ on $S$.
\end{proof}

Choose one lift $v_i$ at each vertex $i$ and set $s_i=s(v_i)$. Write $(i,g)=D_gv_i$. For each edge $a:i\to j$ its lift from $(i,0)$ ends at $(j,c_a)$ with
\begin{equation}\label{edgelabel}
             \ell_a=s_i-s_j+c_a,\qquad c_a\in\Gamma .
\end{equation}
Signed sums of the $c_a$ along closed walks generate $\Gamma$ by Proposition~\ref{glue}. A change of vertex lifts changes these labels by a coboundary.

\begin{proposition}\label{approx}
There is a sequence of positive lengths $\ell_{a,n}\to\ell_a$ on the same graph such that the corresponding forms $\alpha_n$ have cyclic period groups $\delta_n\Z$ and distinct critical values modulo $\delta_n$. There are maps of covering graphs sending each edge to its namesake. On any given finite convex set of lifted vertices the maps eventually identify the full path diagrams in both directions, including the choices of cuts and the zero products.
\end{proposition}
\begin{proof}
The group $\Gamma$ is free abelian of finite rank as a finitely generated subgroup of $\R$. Approximate the inclusion $\Gamma\hookrightarrow\R$ on a basis by homomorphisms $p_n:\Gamma\to\Q$. Their nonzero images are cyclic, say $\delta_n\Z$. For every finite subset of $\Gamma$, $p_n$ is eventually injective on that subset, by taking differences. Choose $s_{i,n}\to s_i$ pairwise distinct modulo $\delta_n$ for each $n$. This is possible by avoiding finitely many discrete sets successively. Put
\[
          \ell_{a,n}=s_{i,n}-s_{j,n}+p_n(c_a).
\]
For large $n$ all lengths exceed $m/2$. The new absolute periods are exactly $\delta_n\Z$ by the closed walks. Proposition~\ref{glue} and Remark~\ref{log} now give the desired forms and covers. In the graph coordinates the map is
\[
                   q_n(i,g)=(i,p_n(g)).
\]
It respects arrows, turns and projection to $G$. The formula uses reference lifts of the new vertices with values $s_{i,n}$, obtained by fixing the primitive at one vertex and lifting paths using \eqref{edgelabel}.

Fix a finite convex set $S$. For large $n$ the range of the new values on $q_nS$ is bounded by one constant $T$. Thus any oriented walk between members of $q_nS$ has at most $\lfloor 2T/m\rfloor$ edges. Form the finite set $S'$ of all vertices reached from $S$ by at most that many steps in either direction, including $S$. For large $n$ the map $q_n$ is injective on $S'$. Lift the projected edge word of any proposed new walk starting at its prescribed lift in $S$. Its terminal vertex lies in $S'$ and has the same image as the prescribed endpoint in $S$, so the two agree. Convexity places the entire lifted walk in $S$. Thus no additional walks or cuts occur. Reversing the same words proves the other direction.
\end{proof}
\begin{proof}[Proof of the finite approximation in Theorem~A]
Take the convex hull in Lemma~\ref{finitewalk} and apply Proposition~\ref{approx}. The rescaled form $\alpha_n/\delta_n$ is logarithmic with period group $\Z$. The image vertices lie in a finite consecutive block of its critical lifts. Use the directed vanishing cycles for that block and then restrict to the image vertices. Lemma~\ref{sol} identifies precisely their morphisms and products. The larger consecutive block may contain many other vertices. Neither a uniform bound on its size nor a single finite model for the entire dense set is asserted.
\end{proof}
The compact Riemann surfaces in the approximation may vary. The assertion concerns the finite categories and convergence of lengths in the coordinates of Proposition~\ref{glue}.

\subsection{A finite diagram for dense periods}\label{gridbounds}
For the form \eqref{example} with $a/b$ irrational the deck graph is the integer grid, with $x$ increasing the first index and $y$ increasing the second. Its order intervals are finite rectangles. The full subcategory on a rectangle $[0,M]\times[0,N]$ has nonidentity morphisms only along its rows and columns.

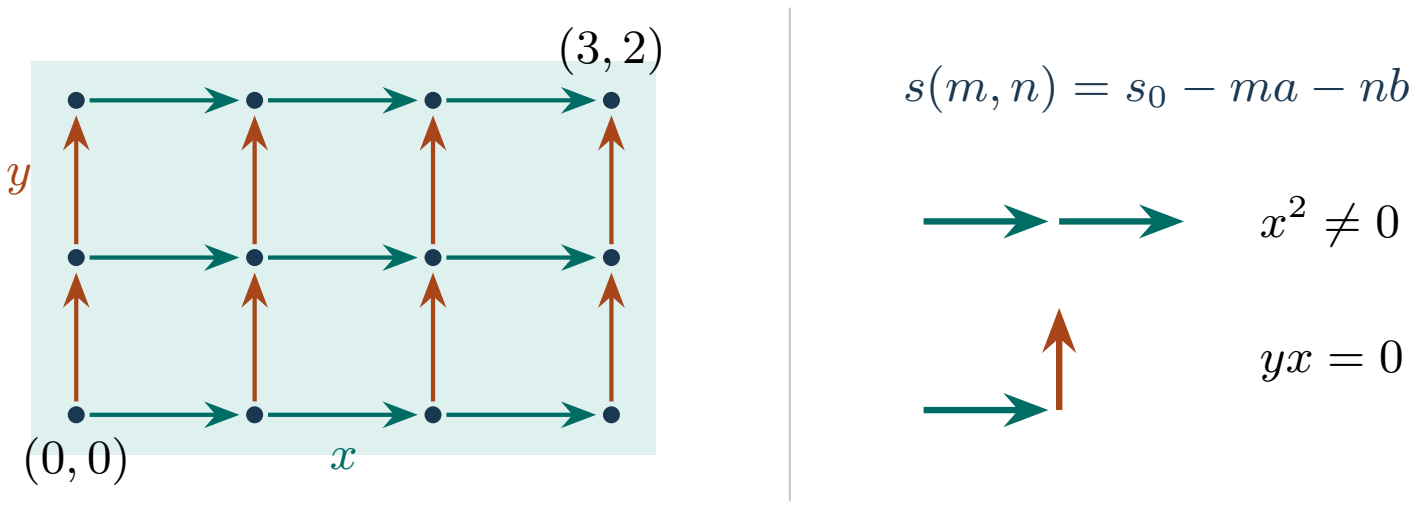
\begin{figure}[ht]
\centering
\begin{tikzpicture}[>=Stealth,x=1.18cm,y=1.04cm,font=\small]
\fill[mist](-.25,-.25) rectangle (3.25,2.25);
\foreach \j in {0,1,2}{
 \foreach \i in {0,1,2}{
  \draw[sea,thick,->](\i+.075,\j)--(\i+.915,\j);
 }}
\foreach \i in {0,1,2,3}{
 \foreach \j in {0,1}{
  \draw[rust,thick,->](\i,\j+.085)--(\i,\j+.905);
 }}
\foreach \i in {0,1,2,3}{
 \foreach \j in {0,1,2}{
  \fill[ink] (\i,\j) circle(1.6pt);
 }}
\node[below] at (0,-.02) {$(0,0)$};
\node[above] at (3,2.04) {$(3,2)$};
\node[sea] at (1.5,-.28) {$x$};
\node[rust] at (-.32,1.5) {$y$};
\draw[gray!45](4,-.55)--(4,2.59);
\node[anchor=west,ink] at (4.53,2.07) {$s(m,n)=s_0-ma-nb$};
\draw[sea,very thick,->](4.75,1.23)--(5.45,1.23);
\draw[sea,very thick,->](5.51,1.23)--(6.21,1.23);
\node[anchor=west] at (6.53,1.23) {$x^2\ne0$};
\draw[sea,very thick,->](4.75,.03)--(5.45,.03);
\draw[rust,very thick,->](5.51,.03)--(5.51,.68);
\node[anchor=west] at (6.53,.34) {$yx=0$};
\end{tikzpicture}
\caption{A finite convex set of critical lifts for $a/b$ irrational. Paths that turn still appear as lists in the bar resolution, although their products vanish.}
\label{grid}
\end{figure}

Take a logarithmic model with coprime positive integral periods $p,q$ and $p>N$, $q>M$. The map $(i,j)\mapsto pi+qj$ to the downward deck index is injective on the rectangle. Moreover, a directed walk between the images of two vertices with index differences $(\Delta i,\Delta j)$ must have nonnegative step counts
\[
          (u,v)=(\Delta i+kq,\ \Delta j-kp),\qquad k\in\Z .
\]
For $k>0$ the second count is negative, and for $k<0$ the first is negative. Thus only $k=0$ is possible, for any two vertices of the rectangle. This proves directly that the diagram is full and convex. For $a=1$, $b=\sqrt2$, the choice $(p,q)=(5,7)$ works for Figure~\ref{grid}. For coprime pairs with $p/q\to a/b$ and $q\to\infty$, the rescaled lengths $(bp/q,b)$ converge to $(a,b)$ as in Proposition~\ref{approx}.

\section{Reconstruction from the filtered trajectory algebra}\label{sec:recon}

Proposition~\ref{glue} reduces the proof of Theorem~E to recovering the individual edges, their lengths and the matching $\sigma$ from the algebra. The difficulty is to distinguish arrows with the same source, target and energy.

\subsection{Recovering the arrow lines}
Put $\ell(1_i)=0$ and give both the quotient and the completion the filtrations induced by the numerical values of $\ell$. Concretely the completed filtration has arbitrary coefficients supported on paths of energy at least the indicated threshold.

In this section $B=A/J^3$ denotes the truncated algebra, distinct from the reversed model $B^-$. Put $R=\Jac(B)$. The image of $J$ is nilpotent with semisimple quotient, so $R=J/J^3$. Write
\[
            E=B/R,\qquad V=R/R^2,\qquad U=R^2 .
\]
The primitive idempotents of $E\cong\kk^M$ give the vertex set. Both $V$ and $U$ are canonically $E$-bimodules. The product
\[
                    V\otimes_E V\longrightarrow U
\]
is well defined because $R^3=0$. For $v\in V$ let $T_v:V\to U$ be the linear map $w\mapsto wv$.

\begin{lemma}\label{rank}
The arrow lines in $V$ are exactly the one-dimensional subspaces $\kk v$ with $\rank T_v=1$. This characterization includes loops and parallel arrows of equal energy.
\end{lemma}
\begin{proof}
Use the path presentation only to check the intrinsic test. Write $v=\sum_a u_a a$. The map $\sigma$ permutes the arrows. For the basis vector $\sigma(a)$,
\[
                T_v(\sigma(a))=u_a\,\sigma(a)a ,
\]
since $a$ is its only permitted predecessor. Distinct length-two paths remain linearly independent in $U$. Consequently $\rank T_v$ equals the size of the support of $v$ in the arrow basis. This proves the assertion and shows why a linear combination of parallel arrows cannot be confused with an elementary line.
\end{proof}

\begin{proof}[Proof of Theorem~E]
\leavevmode\phantomsection\label{finishE}%
For each arrow line $\lambda\subset V$ recovered by Lemma~\ref{rank}, the right and left actions of the primitive idempotents of $B/R$ determine its source and target, respectively. Among the recovered arrow lines there is exactly one $\lambda'$ with $\lambda'\lambda\ne0$. It is the line of the permitted successor, since every arrow has precisely one such successor. This restriction is essential. For $0\ne v\in\lambda$, adding any vector in $\ker T_v$ to a generator of $\lambda'$ leaves its product with $v$ unchanged. The filtration on $V$ is induced by intersecting $F^{\ge t}B$ with $R$ and taking its image in $R/R^2$. Recover the edge length by
\[
               \ell(\lambda)
                  =\max\{t:\lambda\subseteq F^{\ge t}V\}.
\]
Adding products of two arrows to a representative cannot cancel its length-one coefficient. Thus the displayed number really is the energy of that elementary trajectory, even if a decomposable word has the same energy. Proposition~\ref{glue} recovers the differential. Conversely an isomorphism of differentials respects the lengths and the local turn, hence induces a filtered algebra isomorphism. A path basis of $B$ consists of $M$ vertex idempotents, $2M$ arrows and $2M$ permitted paths of two arrows, giving the dimension.

The dimension in arrow length $n\ge1$ is $2M$ since a first arrow has a unique continuation. Hence the completion by arrow length consists of arbitrary series in the paths. The two filtrations are cofinal since the edge lengths have a positive minimum and a finite maximum. In the completion the ideal $I$ of series with vanishing constant term is the Jacobson radical. Indeed $1-yx$ has the convergent geometric inverse for every $x\in I$ and $y\in\widehat A$, and the quotient by $I$ is semisimple. Each series supported in lengths at least three belongs to the algebraic power $I^3$, by grouping it according to its first three arrows, of which there are finitely many possibilities. Hence $\widehat A/I^3=B$ with the same quotient filtration.

Finally two functions with the same logarithmic differential on a connected surface differ by a nonzero factor. Normalizing the critical modulus to one leaves a rotation. The sharpness assertion follows in Section~\ref{sec:sharp}.
\end{proof}

\begin{corollary}[A recognition test]\label{recognition}
For data as in Proposition~\ref{glue}, a normalized logarithmic realization with period group $\Z$ and distinct critical values exists exactly when the following tests hold.
\begin{enumerate}
\item The signed lengths on a fundamental cycle basis of $G$ are integers with greatest common divisor one.
\item Starting at one vertex, subtract lengths along a spanning tree, changing signs for reversed traversals. The resulting vertex values are distinct modulo one.
\end{enumerate}
When the tests hold, the degree is $\sum_a\ell_a$. The profiles over zero and infinity are the sums of lengths on the $\sigma$-cycles and $\tau$-cycles, respectively.
\end{corollary}
\begin{proof}
The closed walks give the entire period group because $G$ is a deformation retract. The first test makes the second independent of the tree. Now apply Remark~\ref{log} and count the degrees of the end coordinates in Proposition~\ref{glue}.
\end{proof}

\subsection{Sharpness on the three-punctured sphere}\label{sec:sharp}
For the two loops of \eqref{example} we have
\[
           A=\kk[x,y]/(xy),\qquad
           B=\kk\{1,x,y,x^2,y^2\}
\]
where braces in the second expression denote a vector space basis. For $w=ux+vy$ the matrix of $T_w$ in the indicated bases of $R/R^2$ and $R^2$ is $\operatorname{diag}(u,v)$. In particular the two lines remain detectable at $a=b$.

Reversing \eqref{example} to $-\alpha_{a,b}$ reverses the arrows and exchanges the permitted and forbidden pairs. Its algebra in degree zero before any Koszul regrading is
\[
                  \kk\langle X,Y\rangle/(X^2,Y^2).
\]
Its quotient by the square of the arrow ideal is filtered-isomorphic to $A/J^2$ via $x\mapsto X$, $y\mapsto Y$. The multisets of peripheral periods are different, since the numbers of positive periods differ. Hence the two differentials are not isomorphic. This proves sharpness even in the normalized logarithmic case $a=b=1$.

Conversely the unfiltered algebra $A$ is independent of $a,b$. For coprime positive integers $p,q$ the normalized potential is
\[
               f_{p,q}(z)=
             \frac{(p+q)^{p+q}}{p^p q^q}\, z^p(1-z)^q .
\]
Its critical value is $1$ and its degree is $p+q$. Consequently covers of arbitrarily different degrees can have isomorphic unfiltered algebras and isomorphic arrow completions. The real indices in Theorem~E are essential.

\subsection{Parallel solitons on a twice-punctured torus}\label{parallel}
Take two vertices $P_0,P_1$, arrows $a_1,a_2:P_0\to P_1$ and $b_1,b_2:P_1\to P_0$. Set
\[
    \sigma=(a_1\ b_1\ a_2\ b_2),\qquad
    \tau=(a_1\ b_2\ a_2\ b_1),\qquad
    (\ell_{a_1},\ell_{a_2},\ell_{b_1},\ell_{b_2})=(1,1,1,\sqrt2).
\]
Each permutation has one cycle, so Proposition~\ref{glue} gives two ends. The Euler characteristic of the graph is $2-4=-2$, hence the compactification has genus one. The signed lengths on a cycle basis can be taken to be $0,2,1+\sqrt2$, giving a dense period group. The two peripheral periods are just $\pm(3+\sqrt2)$. Thus even a cyclic group of peripheral periods can coexist with dense absolute periods.

The two arrows $a_1,a_2$ lift from one source to the very same target, since their lengths agree. They have the same central charge. Nevertheless multiplication by $b_1$ on the left kills $a_2$ and retains $a_1$, while multiplication by $b_2$ does the reverse. Lemma~\ref{rank} makes this distinction without any prior choice of the four arrows.

\subsection{Deck labels and edge lengths}
It is useful to separate the real lengths from the discrete information needed to construct the category upstairs. Fix a connected graph with its permitted turns and an abelian deck group $\Gamma$ written additively. A labeling $c_a\in\Gamma$ gives the lifted arrows $(i,g)\to(j,g+c_a)$ as in \eqref{edgelabel}. The class of these labels belongs to $H^1(G;\Gamma)$.

\begin{proposition}\label{deck}
With the vertices, arrow lines and deck group downstairs identified, the lifted path category with deck action is determined up to equivariant relabeling over these data by $[c]\in H^1(G;\Gamma)$. Conversely the equivariant category with these identifications determines $[c]$. For a fixed embedding $\Gamma\subset\R$, two choices of lengths with the same signed periods differ by
\[
                   \ell'_a-\ell_a=b_i-b_j,\qquad a:i\to j.
\]
The set of positive choices in this class is convex.
\end{proposition}
\begin{proof}
Changing the lift at $i$ to $(i,t_i)$ changes $c_a$ to $c_a+t_i-t_j$. Conversely this change yields an equivariant isomorphism by translating the copy of each vertex. Use the given arrow lines in $J/J^2$ downstairs. The orbit decomposition splits this quotient by terminal lift, since a product of nonempty paths lifts uniquely from its chosen source. Each arrow line lies in just one summand. Choosing one source lift for each vertex, the target of its lifted arrow gives $c_a$. This yields the stated converse. A real cochain on a graph with zero sum on every closed walk is a coboundary, as one sees by integration on a spanning tree. Positivity is a finite system of strict linear inequalities.
\end{proof}

For the cylinder this explains which choices in a lifted soliton description may be changed without changing the category. Translating vertex representatives changes the labels by a coboundary. Varying the vertex primitives with the absolute periods fixed preserves the abstract lifted category while it can change the filtered algebra. The inequalities in Proposition~\ref{deck} describe the class of real differentials. For logarithmic maps with distinct critical values one must additionally remove the coincidences modulo the period, as in Corollary~\ref{recognition}.

\section{Wrapped thimbles and continuation}\label{sec:spine}

To complete the proof of Theorem~A, we identify the intervals between consecutive inner feet with elementary wrapped morphisms and compute their products.

\subsection{Exact arcs and the spine}
The coordinate $y=h$ is single-valued and $\dd x=\re\alpha$ is global. In particular
\[
                   \lambda_0=-y\,\dd x,\qquad \dd \lambda_0=\dd x\wedge \dd y .
\]
On the inner collars take $(p,q)=(y,-x)$ and on the outer collars take $(p,q)=(-y,x)$. The coordinate $q$ is periodic with period the circumference of the corresponding cylinder. We have $\lambda_0=p\,\dd q$ and positive wrapping increases $q$. In the situation of \eqref{data} the projected motion in the $f$-plane is clockwise on small circles about zero and counterclockwise on large circles.

\begin{lemma}\label{exact}
There is a Liouville form $\lambda$ agreeing with $\lambda_0$ off small neighborhoods of the zeros, with positive area form and with $\lambda|_{L_i}=\lambda|_{K_i}=0$. Both families are disjoint within themselves. The only mixed intersections are $L_i\cap K_i=\{c_i\}$, transversely.
\end{lemma}
\begin{proof}
At a zero choose a chart $w-s=\zeta^2$, $\zeta=u+iv$. The form $\lambda_0$ is smooth and $\dd \lambda_0=4|\zeta|^2\,\dd u\wedge \dd v$ in this chart. The lines $v=u$ and $v=-u$ give the two thimbles locally, since the condition on them is $\re(\zeta^2)=0$. Add
\[
               \eps\,\chi(|\zeta|)(u\,\dd v-v\,\dd u)
\]
in disjoint such charts, with the cutoff equal to one near the center and zero outside a smaller disk in the chart. The term vanishes on every line through the origin. Its differential is positive near the center and for small $\eps>0$ the original area dominates on the transition annulus. The Liouville vector field equals $p\partial_p$ at infinity. On either half-cylinder the vertical rays over the different boundary occurrences are disjoint, including the two rays from one vertex on the same cylinder. The two signs of $h$ separate the families away from the graph. The local lines give their transverse mixed intersections.
\end{proof}

\begin{lemma}\label{spine}
Truncate at $|h|=T$ for large $T$. The union of the inner circles and the truncated $L_i$ is a deformation retract. On collapsing each truncated $L_i$ one obtains $G$ with the inner intervals oriented by positive wrapping. The analogous construction using outer circles and $K_i$ gives $G$ with all edges reversed.
\end{lemma}
\begin{proof}
Compose inclusion of the indicated union with retraction to the critical level as in Lemma~\ref{graph}. This collapses the disjoint arcs to vertices and maps each interval between successive feet homeomorphically on the interior of an edge. It identifies the quotient graph with $G$. Collapsing this forest in the union is a homotopy equivalence. Thus so is inclusion, and the latter is a cofibration, as is seen by triangulating the truncated surface relative to the union. The assertion on the other side follows by reversing the form.
\end{proof}

A relative path with endpoints on two specified arcs can be closed up to their centers along the arcs. Since the arcs are contractible this identifies relative homotopy classes with reduced edge words in $G$ between the corresponding vertices. In particular a positive boundary path has a unique word, even when it goes around a circle more than once. A concatenation of positive paths is reduced. It is a single boundary path exactly when the terminal foot of the first agrees with the initial foot of the second. If the feet disagree the word switches branches at the collapsed arc. This test uses the actual feet, including when the two feet of the same arc lie on the same circle.

\begin{lemma}\label{bands}
Individual elementary trajectories correspond bijectively to the edges of $G$. The outer edge dual to an inner edge runs along the same trajectory in reverse. In the relative class of each elementary trajectory there is a band from the inner edge to its reversed outer edge, with lateral boundaries on the two pairs of thimbles.
\end{lemma}
\begin{proof}
Choose the upper boundary interval from value $s$ to value $t<s$ on the lifted sheet of an edge. The cylinder charts of Proposition~\ref{glue} identify it on its other side with a single lower interval. Continuing vertically in both directions gives the strip
\[
                           t<\re w<s .
\]
It lifts to the universal cover since it is parametrized by a simply connected domain. There its interior is embedded, as witnessed by the primitive coordinate. Its vertical sides are halves of the corresponding $L$ arcs above and $K$ arcs below, and the lower horizontal section runs in the reverse direction under positive wrapping. At the two zeros the interior angles are $\pi/2$ by the square root charts. The closure downstairs can have identifications. This description uses only the occurrences on the two specified sheets and permits arbitrary critical values on other sheets.
\end{proof}

\subsection{Line fields and degrees}\label{sec:grading}
We use a common line field to grade the two families of arcs, following \cite[\S2.1]{HKK} and \cite[\S2]{LP}. The mixed intersections then determine the relative grading of the two models.

Choose a line field $\eta$ tangent to the $L_i$ along those arcs and radial on the inner collars. It exists by Lemma~\ref{spine}. Indeed these specifications agree on the feet and give a section on a spine with collars. Trivialize the tangent bundle of the surface with boundary and extend the resulting circle-valued map by retraction, smoothing relative to the arcs and ends. This determines the homotopy class relative to the prescribed part. Take the extension invariant in $p$ far out on the outer ends. A line field, possibly unoriented, defines the Maslov grading by lifting the angle modulo $\pi$. Give the $L_i$ lift zero. Use the convention that at a transverse intersection from the first graded curve to the second, the degree is
\begin{equation}\label{maslov}
               \left\lceil(\vartheta_1-\vartheta_0)/\pi\right\rceil ,
\end{equation}
where the $\vartheta_k$ are lifted angles relative to $\eta$. Thus a small positive rotation of the source against a fixed target contributes degree zero. Grade each $K_i$ with angle $-\pi/2$ at $c_i$ in conformal coordinates. Then $c_i$ from $L_i$ to $K_i$ has degree zero.

With angles increasing counterclockwise, \eqref{maslov} is the index of \cite[(2.15)]{HKK} with the arguments interchanged. We move the source positively. For a disk with $m$ inputs the arcs appear in travel order on the counterclockwise boundary \cite[\S3.2]{GPS}. At a transverse input, closing the tangent lines by the short clockwise rotation subtracts $\pi$ times its degree from the difference of the chosen lifts. At the output the order is reversed, so the corresponding integer is one minus the output degree. The clockwise closing is the decaying one. In an upper half-disk model with incoming and outgoing boundary lines of arguments $\theta_-$ and $\theta_+$, the first positive mode is $e^{i\theta_+}z^\beta$, where $0<\beta<1$ and $\pi\beta=\theta_--\theta_+\bmod\pi$. On a small indentation traversed from left to right this gives rotation $-\pi\beta$. The lifted angles along the sides telescope in a trivialization over the disk. Thus the Maslov index of the closed boundary condition is $d_{\rm out}-1-\sum d_i$. The disk index for a fixed domain is one plus this number, by the graded index formula in dimension one \cite{SeiGr,Sei08}. Adding $m-2$ domain parameters for $m\ge2$ gives the degree convention below. For a nonconstant strip one divides by translation. This also explains the choice of sign at a small positive source push.

\begin{lemma}\label{wind}
For positive wrapping along an elementary outer interval, the change in angle of the radial line relative to $\eta$, corrected by the chosen lifts at the two feet, gives degree one. More precisely, transport the lifted radial line from the starting $K_i$ along this interval. Its terminal lift is the prescribed lift on the ending $K_j$ minus $\pi$. Along an outer path of $n$ edges the difference is $-n\pi$.
\end{lemma}
\begin{proof}
Orient the truncated band of Lemma~\ref{bands} with the interior on the left. Starting just before the left saddle it passes from $L_i$ to $K_i$, along the outer interval, from $K_j$ to $L_j$, and back along the inner interval. Use a conformal metric on the band. Round the six corners by positive quarter turns. The lifted tangent of this disk changes by $2\pi$ relative to the extending line field, since the latter has zero boundary winding in a trivialization over the disk.

Write $k_i,k_j$ for the prescribed lifts of the radial line at the two outer feet, and $\Delta$ for the change of the radial lift along the outer interval. Along the $L$ legs and the inner interval the relative tangent angle is constant. Along the outward $K_i$ leg and the returning $K_j$ leg the contributions add up to $k_i-k_j$. The tangent to the outer interval differs from its radial line by a constant quarter turn. Consequently
\[
                  2\pi=6\frac{\pi}{2}+k_i-k_j+\Delta .
\]
This is $k_i+\Delta=k_j-\pi$. The changes telescope on concatenating intervals.
\end{proof}

\subsection{Orientation lines and a change of grading}\label{sec:sign}

We describe the precise signed category used below. There are two gradings in this construction. The auxiliary grading is chosen to use ordinary Spin orientation lines in Floer theory. The second grading comes from $\eta$ and is the one that enters the theorems. An orientation of every individual arc need not orient $\eta$ over the surface. For example, if the two ends of an arc go to the same inner circle, an orientation along the arc is inward on one leg and outward on the other, incompatible with one choice of radial orientation on the entire circle.

The oriented surface $X$ retracts to a graph, so its tangent bundle is trivial. Choose a nowhere-zero vector field $\xi$ on a compact truncation and extend it over the ends, using its span as an auxiliary line field. Far out we take the coefficients in the frame $(p\partial_p,\partial_q)$ to be independent of $p$, allowing dependence on $q$. This is achieved by making the coefficients constant along each radial ray in a collar of the truncation and continuing along that ray. Each arc is contractible. Choose a lift of its tangent angle relative to $\xi$, orient the arc by this lift, take its Spin structure and transport all data along the chosen wrappings. In this convention the integer intersection degree $d$ is given by \eqref{maslov} relative to $\xi$. Its parity is the Floer parity for these lifts, normalized by a degree-zero Morse minimum on a small positive source push. The Spin construction uses a free integral orientation line $o_x$ of rank one for each transverse generator $x$ \cite[\S3.2, (3.29)--(3.30)]{GPS}. We tensor these lines with $\kk$. A regular isolated disk supplies a signed isomorphism from the ordered tensor product of its input lines to the output line. Gluing is the source of the usual Koszul signs. We use the integer lifts of the index, possible here because the tangent bundle has been trivialized.

We write tensor factors in composition order, with the last morphism on the left. To translate the forward order of \cite[(3.1)]{GPS}, first use the suspended bar convention below in forward order. Reverse a tensor of $m$ suspended elements of degrees $u_i$ with the sign $(-1)^{m+\sum_{i<j}u_i u_j}$. This is the graded reversal followed by multiplication by $-1$ on each letter. It interchanges the two factors of the deconcatenation coproduct by the graded flip. Conjugation therefore takes coderivations to coderivations and preserves the square-zero identity. On unsuspended binary products the sign is $(-1)^{d(x)d(y)}$ for the interchange of $x,y$. In particular this preserves the unit. This change of order is separate from the change of grading below.

Write $d_\eta$ for the desired degree relative to $\eta$ and $r=d_\eta-d$. Transport the two gradings together. For a disk contributing to an operation of arity $m$,
\begin{equation}\label{eq:weight}
   d_{\rm out}=\sum d_i+2-m,\qquad
   d_{\eta,\rm out}=\sum d_{\eta,i}+2-m,\qquad
   r_{\rm out}=\sum r_i .
\end{equation}
Indeed the difference of the two index formulas is the winding of the change of trivialization of the projectivized tangent bundle along the disk boundary. That change extends over the disk, and the lifts along each side telescope. The same argument for moving boundary conditions uses the transported grading on the traced strip. It gives weight zero for continuation elements, starting with the small Morse minimum. This is an auxiliary $\Z$-grading, independent of the real period length.

\begin{lemma}\label{lem:sign}
Write suspended inputs $z_i=sx_i$ in tensor order, with $s$ of degree $-1$, and put $u_i=d(x_i)-1$, $r_i=r(x_i)$. For suspended operations $b_m$ of degree one and weight zero, put
\begin{equation}\label{twistsign}
  b_m^\eta(z_1,\ldots,z_m)=
     (-1)^{\chi(z_1,\ldots,z_m)}b_m(z_1,\ldots,z_m),\qquad
  \chi=\sum_{i<j}r_i u_j .
\end{equation}
The resulting operations satisfy the suspended $A_\infty$-identities with reduced degrees $u_i+r_i$. The differential is unchanged. Strict units are preserved. The same prescription on suspended components of weight-preserving $A_\infty$-functors preserves the functor equations.
\end{lemma}
\begin{proof}
For an insertion on a consecutive block $B$, let $z/B$ denote the list with the block replaced by its output. This output has old reduced degree $\sum_{i\in B}u_i+1$ and weight $\sum_{i\in B}r_i$. Hence
\[
  \chi(z|_B)+\chi(z/B)
       =\chi(z)+\sum_{i<\min B}r_i \pmod 2 .
\]
The last sum occurs a second time in changing the Koszul sign for moving the inner operation across the preceding inputs. Each term of the new identity is therefore the old term times the same sign $(-1)^{\chi(z)}$. For functor components the suspended degree is zero. For a partition into consecutive blocks, the sum of their internal exponents and the exponent on the outputs is exactly $\chi(z)$. This proves the functor assertion by the same insertion calculation.

We use tensor order $x,y$ for the product $xy=x\circ y$, and $b_m=-s\mu_m(s^{-1})^{\otimes m}$ with the graded tensor rule. In particular $b_1(sx)=-s\mu_1(x)$ and $b_2(sx,sy)=(-1)^{d(x)}s(xy)$ in the auxiliary convention. After desuspension with the new degrees,
\[
                   x\cdot_\eta y=(-1)^{r(x)d(y)}xy .
\]
The two unit products are unchanged, since a unit has $d=r=0$. Higher operations containing a strict unit remain zero.
\end{proof}

\begin{definition}\label{def:signed}
We use $\W(X)$ on the indicated objects with the following convention. Form the signed directed Floer category on the two families of arcs and cofinal wrapped copies with their auxiliary gradings. Localize at the continuation classes, retaining the weight $r$. Apply Lemma~\ref{lem:sign} to this category and to the functor from the directed category. The resulting degrees are $d_\eta$. Below all cohomological degrees, products and Massey products use this convention.
\end{definition}

Let $\mathcal O$ be the directed category. A label records a positive isotopy from an initial arc, and different copies of the same arc may have distinct labels. We use the order in which $\mathcal O(S,T)=CF^*(S,T)$ for $S>T$. We require two cofinality properties, as in \cite[after Corollary 3.38]{GPS}. For each $S$ choose
\[
 S=S^{(0)}<S^{(1)}<\cdots
\]
by further positive pushes, cofinal in the wrapping category of $S$. Also, for every label $T$ require $S^{(n)}>T$ for all sufficiently large $n$. We invert the continuation classes from $S^{(n+1)}$ to $S^{(n)}$, using the indicated extensions of the isotopies.

To arrange both properties, start with the finite ordered lists needed for a calculation, keeping separate labels for different lists. Retain the prescribed relations within each list and impose no relations between different initial lists. At every subsequent stage add a row of further pushes above all earlier labels. Continue each initial label in successive rows, with the tails giving the sequences for the new labels. Take the total Reeb times to infinity and choose the pushes generically so that every finite chain is mutually transverse. The first property follows from \cite[Lemma 3.29 and Remark 3.31]{GPS}, and the order of the rows gives the second. The Floer data on the initial lists extend by induction on the length of a chain. We include in the localization any additional continuation classes used to compare copies, with the same transported gradings.

In the cone and quotient description of localization \cite[\S3.1.3, Definitions 3.35--3.36]{GPS}, use the same cohomological shifts for $d$ and $d_\eta$. The continuation cocycle can be chosen of weight $r=0$ by \eqref{eq:weight}. Thus the cone differential has weight zero. Give a quotient word the sum of the weights of its letters. Every contraction in the differential and in the operations preserves this weight, and so does the localization functor. Lemma~\ref{lem:sign} applies upstairs and downstairs in this construction. In particular it leaves multiplication by a continuation class of both degrees zero unchanged.

To compare with ordinary wrapping, first forget the extra gradings. For any selected pair we have
\[
 \varinjlim_n H^*\mathcal O(S^{(n)},T)
 =\varinjlim_n \HF^*(S^{(n)},T)
 \cong\HW^*(S,T).
\]
The equality uses eventual comparability with $T$, and the isomorphism uses geometric cofinality. Target continuations act invertibly on this limit by \cite[(3.47)--(3.48)]{GPS}. The proof of \cite[Lemma 3.37]{GPS} thus identifies it with the cohomology of the localization, both for our families and after adjoining the other objects of a full wrapping poset. To compare choices we use a common enlargement as in \cite[Proposition 3.39]{GPS}. On the selected arcs the comparison preserves $r$ by transport of the gradings and \eqref{eq:weight}.

We keep the auxiliary choices fixed. The path presentations and the two isomorphism statements below hold for each such choice. The use of \eqref{twistsign} specifies the signed convention for a possibly unoriented $\eta$. We do not identify the new integer degrees with the Spin parities of the initial arcs.

\subsection{Wrapped intersections}\label{sec:wrap}
The description of surfaces in \cite[\S3.3]{HKK} suggests a basis indexed by boundary paths. To compute the direct limit we track the relative homotopy class of each intersection through continuation.

We use geometric wrapping \cite[Definition 3.25, Lemma 3.26 and (3.46)--(3.49)]{GPS}. In particular the transition maps are products with small positive continuation elements and the product can be computed by moving the first object positively and the last negatively. Work over $\kk$ throughout.

Use $\iota_{X_H}\dd \lambda=-\dd H$. Write $C_i$ for either family of arcs, using one family at a time. On its ends choose a radial Hamiltonian with $H'(p)=\psi(p)$ rising to $1$, then equal to $1$. For time $a>0$ the image $C_i^a$ there has equation
\[
                         q=q_{\rm foot}+a \psi(p).
\]
Write $\mathcal D_{ij}$ for the set of positive lengths of oriented end paths from feet of $C_i$ to feet of $C_j$. Full turns add the corresponding circumference, so each set is locally finite with positive minimum if nonempty. Call a time regular if it avoids all these sets for the family. Normalize the Hamiltonian to equal $p$ on the far tails, choosing a common radial profile. Its flow is homogeneous there and preserves the condition of compactly supported primitives. Continuously translating all ends at unit speed is cofinal in positive wrappings, by the Reeb-flow criterion in \cite[Lemma 3.29 and Remark 3.31]{GPS}.

\begin{lemma}\label{finite}
For any finite collection of positive regular times one can use a common $H$ so that $C_i^a\cap C_j$ consists of one point for each path of length $0<d<a$ and one core point for $i=j$. The path point has $\psi(p)=d/a$ and $\psi'(p)>0$. All differentials are zero. In the $L$ family all degrees are zero. In the $K$ family the degree is the number of edges of the path, the core point having degree zero.
\end{lemma}
\begin{proof}
Let $M$ bound the times and choose a small $c>0$ such that $Mc$ is less than the least positive distance in the family. On each arc in the compact part choose a function with a unique nondegenerate minimum and increasing toward the two ends, equal to $p$ near the cutoff. It extends to a Hamiltonian linear in $p$ near that cutoff and with vanishing differential at the chosen minimum. Use disjoint tubular neighborhoods, and multiply by $c$. For $0<a\le M$ the flow in this region is a small graph perturbation. In symplectic coordinates along an arc the normal displacement divided by $ac$ tends in $C^1$ to the derivative of the chosen function, uniformly as $Mc\to0$. Hence each self pair has the single transverse core point and different arcs have none there. Extend the end speed smoothly from $c$ to $1$, with positive derivative whenever $c<\psi<1$. An additive constant on the entire Hamiltonian gives the normalization on the far tails without changing its flow. The formula on the ends now gives the remaining assertions about intersections.

An intersection of the moved source with the target is labeled by tracing the source isotopy from its original arc. The core label is the empty word. The other labels are the distinct positive words of Lemma~\ref{spine}. Any strip preserves this relative class, by adjoining the isotopy along its source boundary. Thus distinct generators cannot be joined. A strip returning to the same generator has zero area by exactness.

The sheared radial tangent has a positive angle strictly less than $\pi/2$ from the transported radial line. Equation~\eqref{maslov} gives degree zero on the inner ends and Lemma~\ref{wind} gives degree $n$ for a path of $n$ outer edges. The positive graph at the minimum has degree zero.
\end{proof}

The same calculation applies to a pair $C_i^a,C_j^{-b}$ by common Hamiltonian translation. The label traces both isotopies back to the original arcs and has length less than $a+b$. A change of compact perturbation at fixed wrapping displacement gives the deformation isomorphism \cite[Lemma 3.21]{GPS}. It preserves the relative classes by the traced-boundary description. On the integral orientation lines this is an isomorphism of free rank-one groups for each label, hence a sign in primitive bases. We may choose the compact perturbation anew for any finite set of times, carrying the lines along these identifications. In what follows a primitive basis means the image over $\kk$ of an integral generator.

\subsection{Continuation and products}
We first record a fact used for products and for continuation. Suppose three exact curves pass through the same point, pairwise transversely, and the three intersection generators have output degree equal to the sum of input degrees. The triangle with these corners gives an isomorphism of orientation lines. Indeed Stokes' formula gives area zero because each boundary segment starts and ends at the same point on its exact curve. Hence the only map is constant. Its linearization has index zero and trivial kernel. For the latter assertion apply the linear area identity to a kernel vector, using the three tangent lines through the origin and decay at the ends. It has zero energy and vanishes. The three-marked disk has no moduli. The count in primitive bases is consequently $+1$ or $-1$, with the correction \eqref{twistsign} included. One can compute this product with the pairwise transverse triple, since the relevant solution is regular. Alternatively separate the triple point by a small perturbation. The regular isolated triangle persists, and a sequence of additional triangles limiting to the original corners would have total limiting area zero by exactness. It cannot break off any nonconstant component. The implicit function theorem then excludes additional solutions.

\begin{lemma}\label{persist}
For regular times $0<a<a'$ the positive continuation map on $\HF(C_i^a,C_j)$ restricts to an isomorphism of integral lines for every old word, tensored with the coefficient field. The statement includes the empty self word.
\end{lemma}
\begin{proof}
On intervals with no end coincidence this follows from the deformation isomorphism and \cite[Lemma 3.26]{GPS}. We detail the passage through a time $a_0$ of end coincidence. Work with the representatives of Lemma~\ref{finite} for a bounded neighborhood of $a_0$. We use a single Hamiltonian with a fixed strictly increasing portion of its speed profile on this neighborhood. We make no transversality assumption at the time $a_0$ itself. Choose $a_-<a_0<a_+$ very close to $a_0$, with no other wall in between. For each fixed old intersection $P$ at $a_-$, the point and the other old intersections stay in a compact set as $a_-\nearrow a_0$. In fact each positive old length $d$ satisfies $d/a_0<1$. At the wall the only new coincidences are on the linear tail $\psi=1$.

Put $C=C_i^{a_-}$ and $\delta=a_+-a_-$. For this calculation move $C$ by a Hamiltonian $G$ equal to $p$ far out and with $G|_C$ having a nondegenerate minimum at $P$, with $\dd G(P)=0$. Arrange that $G|_C$ has no other critical point. This is possible by prescribing the function on the embedded interval with its two increasing tails and extending in a tubular neighborhood. Choose the start of the region $G=p$ beyond all old intersections but with $\psi<1$ there, sufficiently close to $1$ that the only possible new length farther out is $a_0$. The support of the nonlinear part on the relevant ends can be kept in a fixed compact set and the compact choices have uniformly bounded derivatives as $a_-\nearrow a_0$. For example pull back to $C_i$ by the time-$a_-$ flow, prescribe a smoothly varying minimum in a fixed compact interval, and push forward. The flow preserves $p$ on the tails.

For small enough $\delta$ the new arc $C'=\phi_G^\delta C$ meets $C$ exactly at $P$. This follows by the same small graph argument, using that on both tails the displacement is $\delta$, smaller than any positive self distance. The old intersections with $C_j$ persist transversely in the compact set, and $P$ is fixed. On the remaining tails the displacement from $C_i$ is $a_-\psi(p)+\delta$. It crosses the length $a_0$ once for each newly appearing path, transversely, with no other new intersections. To see the compact assertion uniformly, cut in the strictly increasing part of $\psi$ just specified. At $a_0$ every intersection before that cut is transverse and the cut itself has no intersection. Shrinking the time interval then suffices.

For a sufficiently small push the deformation isomorphism $\HF^*(C,C;\Z)\to\HF^*(C',C;\Z)$ takes the unit to the continuation element \cite[Proposition 3.23 and Definition 3.25]{GPS}. This group is free of rank one, generated by a choice $z$ at $P$. Pull $z$ back to a generator $z_0$ of the self-Floer group. Writing $z_0^2=mz_0$ and $1=uz_0$ gives $um=1$ in $\Z$. Thus the continuation element is primitive. The three curves $C',C,C_j$ meet pairwise transversely at $P$. The small push has degree zero there and the old intersection keeps its degree. The constant triangle calculation therefore gives coefficient $\pm1$ on the old line. The other coefficients vanish by relative classes.

Finally $C'$ and the standard time-$a_+$ arc have the same motion at infinity. Interpolate the two Hamiltonians on the time interval of length $\delta$ from $G$ to $H$. All terminal arcs have the same ends, disjoint from those of $C_j$, since $a_+$ is regular. Concatenate each interpolated push with the remaining path of terminal arcs to the standard endpoint. This last path is compactly supported, hence nonnegative at infinity. We obtain a homotopy with fixed endpoints. The nonnegative version of \cite[Lemma 3.26 and the paragraph following it]{GPS} identifies the map for the last path with the deformation isomorphism. It follows by composition that the two crossing maps agree after this identification. This permits the auxiliary $G$ to depend on the chosen old point. There are finitely many walls in a bounded interval, proving the result.
\end{proof}

\begin{proposition}\label{wrap}
For either family the wrapped morphism space is the direct sum of the unit lines and one line for every finite positive boundary path. Choose primitive generators of the elementary lines. They extend uniquely to a path basis in which the product of two nonunits is their concatenation when the middle feet agree and zero otherwise.
\end{proposition}
\begin{proof}
The direct sum follows from Lemmas~\ref{finite} and~\ref{persist}. The core class at small time is the unit. A triangle implies equality of the output word with the concatenation of the inputs. To see this, trace the Hamiltonian isotopy on the two moved boundary arcs, obtaining a disk with boundary on the original arcs and the three chord paths. Lemma~\ref{spine} rules out an output if the middle feet differ. For equal feet there is only one possible output.

Let the lengths be $d,e>0$. Take $0<r<1$ and times $a=d/r$, $b=e/r$ with $a,b,a+b$ regular. The excluded set of $r$ is countable. Choose the common Hamiltonian of Lemma~\ref{finite} with $c<r$. In the triple
\[
                           C_i^a,\qquad C_j,\qquad C_k^{-b}
\]
the three prescribed intersections coincide on the middle foot at $\psi(p)=r$. The slopes in $(p,q)$ are $a \psi'(p),0,-b \psi'(p)$. The degree condition follows by adding edge counts. The constant triangle therefore gives a unit coefficient $\pm1$. The product in \cite[(3.49)]{GPS} uses this triple, with the source moved positively and the target negatively.

We compare its classes with those obtained by moving only the source. For the output, simultaneous translation through time $b$ takes $(C_i^a,C_k^{-b})$ to $(C_i^{a+b},C_k)$. To see that this deformation gives the identification in the direct limit, put $D=a+b$ and choose $\eps>0$ such that $[D,D+\eps]$ is disjoint from $\mathcal D_{ik}$. Subdivide $0=t_0<\cdots<t_N=b$ with mesh less than $\eps$. Write
\[
 P_m=(C_i^{a+t_m},C_k^{-b+t_m}),\qquad
 Q_m=(C_i^{a+t_{m+1}},C_k^{-b+t_m}).
\]
For $0\le m<N$ the transition maps in the two-variable system are
\[
 \HF^*(P_m)\longrightarrow\HF^*(Q_m)
                  \longleftarrow\HF^*(P_{m+1}).
\]
The left map moves only the source positively and the right map moves only the target negatively. The relative displacement stays in $[D,D+\eps]$, so the ends remain disjoint. Consequently both maps are deformation isomorphisms by \cite[Lemmas 3.21 and 3.26 and the discussion following (3.44)]{GPS}. The broken path from $P_m$ through $Q_m$ to $P_{m+1}$ is homotopic with fixed endpoints to the simultaneous translation across this step. Indeed the triangle between these paths in the two time parameters lies in the same range of relative displacements. Hence the two identifications agree. Each step preserves the traced word and identifies its integral lines.

Composing these identifications proves the claim for the output. The same argument for $(C_j,C_k^{-b})$, starting at $D=b$ and using $\mathcal D_{jk}$, gives the second input in $\HF^*(C_j^b,C_k)$. The first input already uses a positive source push. Thus the coefficient on the concatenated word of boundary length $d+e$ remains a unit in the source direct limit by Lemma~\ref{persist}.

Let $\gamma=(e_1,\ldots,e_n)$ in travel order. If $x_e$ is the selected element of the elementary line, define
\[
                             x_\gamma=x_{e_n}\cdots x_{e_1}.
\]
Each multiplication here is an isomorphism on the tensor product of the relevant lines, so $x_\gamma$ is primitive. The elementary word of a path is unique. Associativity on cohomology identifies every parenthesization with this one. Hence every permitted product in this basis has coefficient $+1$. No comparison of orientations of two distinct triangles is needed. This works for words going around a boundary circle repeatedly, since no two different words are identified.
\end{proof}

\begin{proof}[Completion of the proof of Theorem~A]
\leavevmode\phantomsection\label{finishA}%
For the inner ends, Lemma~\ref{bands} and the upper bypass in Figure~\ref{fig:turn} identify the matching of feet with \eqref{turn}. Proposition~\ref{wrap} gives precisely $A$. We use the minimal model theorem over the vertex ring \cite[\S\S3.3--3.5]{Kel}. Here the chain categories are strictly unital and their units survive on cohomology. Choose the inclusion of the unit classes to be the given units and the contracting homotopy to vanish on the chosen representatives. With the usual side conditions the transferred operations are strictly unital. Since all these cohomology groups are concentrated in degree zero, every transferred operation of arity $k\ge3$ vanishes by its degree $2-k$. This gives the asserted minimal model.

The function $-\int\re\alpha$ on paths between the original arcs is well defined since $\re\alpha$ vanishes on every radial arc. It is additive on products and constant under continuations of a fixed word. On inner end paths it is exactly the increase of $q$. Thus a path of length $\ell$ starting at a lift of value $s$ ends at the unique lift of its terminal zero of value $s-\ell$. By Lemma~\ref{sol}, separating the resulting ordinary category by these endpoint lifts gives \eqref{labels} with its deck action. Lift the elementary generators chosen downstairs to each translate. The resulting basis is deck-compatible and the product is \eqref{labels}. Changing a choice by a sign acts on every word by the product of its letter signs, giving an isomorphic comparison.
\end{proof}

\begin{remark}
This argument uses invariance under changes of cofinal wrapping data and compact Floer perturbations, with the homotopy class of the adapted grading fixed. Different local area corrections in Lemma~\ref{exact} give the same calculation and are joined by convex interpolation. The construction does not assert invariance under arbitrary changes of distinguished paths across the branch values.
\end{remark}

\subsection{Edge counts and the mixed minimal model}\label{sec:weights}
To compute the reverse Yoneda map we refine the period by counting traversals of individual edges. This grading must be preserved by all higher operations of the mixed category.

Let $Q_1$ denote the set of elementary inward arrows and let
\[
   \Lambda=\bigoplus_{a\in Q_1}\Z\mathbf e_a,\qquad
   \nu\left(\sum m_a\mathbf e_a\right)=\sum m_a .
\]
Here $\Lambda$ records signed traversals, and $\nu$ is a homomorphism to $\Z$. Neither is the grading correction $r$ of Section~\ref{sec:sign}.

\begin{lemma}\label{edgeweight}
The wrapped category on the chosen arcs has a model graded additionally by $\Lambda$, with every operation of weight zero. The weights on cohomology are
\[
\begin{array}{c|c|c|c}
 & \text{inward edge }a & \text{outward edge }\bar a
                     & \text{unit or mixed center}\\ \hline
 \wt &\mathbf e_a &-\mathbf e_a&0 .
\end{array}
\]
Here $\bar a$ traverses the interval of $a$ backwards. One may take a strictly unital minimal model of the whole collection preserving this grading.
\end{lemma}

\begin{proof}
Let $\mathbb T_\Lambda=(\Lambda\otimes_{\Z}\R)/\Lambda$. Compose truncation and the retraction and collapse of Lemma~\ref{spine} with the map $G\to\mathbb T_\Lambda$ which sends all vertices to zero and runs once along the coordinate circle $\mathbf e_a$ on the oriented edge $a$. Denote the resulting continuous map by $\chi$. In particular $\chi(c_i)=0$. For each unwrapped arc $C$ lift $\chi|_C$ to a real vector valued map $h_C$ taking value zero at the center. For every labeled push of the arc, lift the whole isotopy starting with $h_C$. This defines $h_{C'}$ for the resulting copy $C'$. Different histories can be labeled separately.

For $x\in C_0\cap C_1$ put
\begin{equation}\label{wt}
                \wt(x)=h_{C_0}(x)-h_{C_1}(x)\in\Lambda
                \qquad(x:C_0\longrightarrow C_1).
\end{equation}
The sign gives the displacement of the lifted path starting at the source center, following the indicated motion and returning along the target to its center. For any disk the pullback of $\chi$ lifts over its domain. Along a side its lift differs from the specified lift by a constant lattice element. Subtraction at the corners shows that the output weight is the sum of the input weights. A sufficiently small Morse continuation generator has weight zero since the two lifts agree at the limiting intersection and their difference is discrete, and composition gives the same fact for a general indicated continuation. A homogeneous cocycle representative of weight zero can be used since the differential preserves the splitting. The cone and quotient argument following Definition~\ref{def:signed} applies verbatim to $\Lambda$, with every formal shift having weight zero. Thus localization preserves the grading, as do the sign correction and comparisons along recorded histories.

An inward boundary chord traces precisely the corresponding edge word of $G$. Lemma~\ref{bands} identifies its dual outer interval with the reversed path between centers. The mixed intersection at a center has weight zero by construction. This gives the table. Finally choose cocycle representatives, complements to cycles and contracting homotopies separately in each weight over $\kk$, retaining the strict units in weight zero. In the usual strictly unital minimal transfer every tree is a composition of weight-preserving maps. This proves the last assertion.
\end{proof}

For example, the endomorphisms $u$ and $ba$ in Section~\ref{sec:cubic} have the same period. Their weights are $\mathbf e_u$ and $\mathbf e_a+\mathbf e_b$, so $\nu(\wt(u))=1$ and $\nu(\wt(ba))=2$. Edge counts do not in general remember the order of a path. We used the full relative word for the vanishing of products in Proposition~\ref{wrap}.

\begin{corollary}\label{bothformal}
In this mixed minimal model both pure subcategories have only the binary product. On the inner subcategory all cohomological degrees are zero. On the outer subcategory a homogeneous element $x$ satisfies $|x|=-\nu(\wt(x))$.
\end{corollary}
\begin{proof}
The stated degrees follow from Lemma~\ref{finite} and the table, including the units. On outer inputs any nonzero output must have degree the sum of the input degrees by weight additivity. The operation $\mu_m$ changes that sum by $2-m$, hence $m=2$. The same conclusion follows on the inner subcategory from concentration in degree zero.
\end{proof}

\section{Reversal of the form and the two Yoneda maps}\label{sec:dual}

Reversal exchanges the two families of thimbles. We identify the quadratic dual and compute both Yoneda maps by counting a mixed quadrilateral with two choices of output.

\subsection{The quadratic dual and the vertex simples}
On the quiver $Q$ let $R$ be the set of forbidden consecutive pairs, always listed in travel order. Each vertex has two departing and two arriving elementary arrows. Indeed each of the two rays on either side can be followed until its first encounter with a zero. This follows from the cylinder description in Lemma~\ref{graph}. The two continuations at a zero make angles $-\pi/2$ and $+\pi/2$ with the incoming velocity. Thus each arrow has one permitted successor and one forbidden successor. The same assertion holds for predecessors. There are $2|Q_0|$ elementary arrows. We allow loops, parallel arrows and arbitrarily long paths.

This is a locally gentle quiver with relations. The resolution below is the right-module version of the linear resolution of \cite[Proposition 3.4]{BH}. We include it to fix the order of the arrows and the signs of the maps representing extension classes. The geometric step is to check that changing $\alpha$ to $-\alpha$ realizes the complementary relations.

\begin{proposition}\label{algdual}
The algebra $A$ is Koszul for the arrow grading, with semisimple degree-zero ring $E=\bigoplus_i\kk 1_i$. Its quadratic dual, with reversed arrows, is $A^-$. Taking Ext for ordinary right modules, the category with morphisms $\Ext^n_A(S_i,S_j)$ has basis the paths of $n$ arrows from $i$ to $j$ in $A^-$, with multiplication given by the relations of $A^-$.
\end{proposition}
\begin{proof}
For $-\alpha$ the elementary trajectory $\bar a$ reverses $a$. The reversed pair $(\bar b,\bar a)$ satisfies the clockwise rule if and only if
\[
                 -v_{\rm in}=-I(-v_{\rm out}),
          \quad\text{equivalently}\quad v_{\rm out}=I v_{\rm in}.
\]
Hence the reversed permitted pairs are exactly the original forbidden pairs read backwards. In the dual path basis the annihilator of the space spanned by forbidden pairs is the span of the complementary reversed pairs. This proves the quadratic description.

Here is a direct resolution, also fixing the side of the modules. In this section $P_i=\Hom_A(-,i)$ denotes a representable module. A forbidden string is a composable list of arrows in which every adjacent pair is in $R$. In degree $n$ of the resolution of $S_i$ take a copy of $P_{v_0}$ for each forbidden string
\[
                v_0\xrightarrow{a_1}v_1\longrightarrow\cdots
                     \xrightarrow{a_n}v_n=i
\]
of length $n$, with its generator placed in internal degree $n$. At $n=0$ take $P_i$. The differential removes $a_1$ and sends the coefficient $p$ to $a_1p$. Consecutive differentials compose to zero. In the path basis all nonzero images of distinct basis elements are distinct, since the last arrow of a nonempty path is unique. A basis vector killed by $a_1$ has a nonempty coefficient path ending in an arrow $b$ with $(b,a_1)\in R$. Removing $b$ from the coefficient and placing it at the beginning of the string produces a preimage. At degree zero the image is exactly the augmentation kernel. This proves exactness and linearity, even though the resolution can be infinite.

Applying $\Hom_A(-,S_j)$ kills the differential. The resulting vector space basis is dual to forbidden strings from $j$ to $i$. To compute the product with signs, put the resolution term of homological degree $n$ in cohomological degree $-n$ and denote the differential by $\partial$. Write $R_i$ for this complex of projectives. Let $t$ be a forbidden string of length $h$ ending at $i$ and starting at $j$. On a summand indexed by a string of length $n$ with terminal substring $t$, let $U_t$ delete that suffix, leaving the projective coefficient alone. Elsewhere $U_t$ is zero. Define
\begin{equation}\label{deletion}
     F_t\big|_{R_i^{-n}}
          =(-1)^{h(n-h)+\binom h2} U_t
          \colon R_i^{-n}\longrightarrow R_j^{-(n-h)}
             \qquad (n\ge h)
\end{equation}
and set it to zero for $n<h$. Removing the first arrow commutes with deleting the terminal substring when $n>h$. Decreasing $n$ by one changes the exponent by $h$ modulo two. Thus
\[
                   \partial F_t=(-1)^h F_t\partial .
\]
At $n=h$ both sides vanish. In particular $F_t$ is closed of degree $h$ in the dg Hom complex.

Let $u$ have length $l$ and end at the start of $t$. Write $(u,t)$ in travel order. If this is a forbidden string then $F_u F_t=F_{(u,t)}$, since for $\sigma(n,h)=h(n-h)+\binom h2=\binom n2-\binom{n-h}2$ one has
\begin{equation}\label{signadd}
                 \sigma(n,h)+\sigma(n-h,l)=\sigma(n,h+l).
\end{equation}
If the junction is permitted in $A$, no forbidden string can have that suffix, so the composition is zero. The augmentation of the target identifies $F_t$ with $(-1)^{\binom h2}$ times the dual of $t$. This sign is $+1$ for each arrow. In the multiplicative basis $[F_t]$ the product is exactly the path product of $A^-$.
\end{proof}

\begin{corollary}\label{dims}
Writing $M$ for the number of zeros, the total Hilbert series of either path algebra for the arrow grading is
\[
                       M+\frac{2Mt}{1-t}.
\]
For each $i$ and each $n\ge1$, $\sum_j\dim\Ext^n_A(S_i,S_j)=2$.
\end{corollary}
\begin{proof}
There are two initial choices and exactly one permitted continuation of each choice. Apply this also to the dual.
\end{proof}

\subsection{The restricted Yoneda functor}\label{sec:pairing}
For a finite directed pair of thimble categories, the mixed bimodule in \cite[(1.13) and Theorem 8.3]{Wan} gives a model for the comparison with vertex simples. In our case the analogous diagonal intersection calculation determines the images of objects. On morphisms we must identify the extension between simples defined by each degree-one outward arrow. For parallel arrows the rank of the map alone does not determine these extensions.

We use the mixed minimal model of Lemma~\ref{edgeweight} throughout. Edge counts constrain the geometric maps, but derived Hom includes cochains of arbitrary weight.
Write $\LL,\K$ for the full subcategories of $\W(X)$ on the $L_i$ and $K_i$. Theorem~A identifies a minimal model of $\LL$ with $A$. Consider the right Yoneda functor \cite[\S\S7.4--7.6]{Kel} restricted to the inward objects
\begin{equation}\label{yoneda}
 \K\ \longrightarrow\ \operatorname{Mod}_{\infty}(A),\qquad
 K\longmapsto \big(L\longmapsto CW^*(L,K)\big),
\end{equation}
using this minimal identification. We compute the induced map on the generators of Proposition~\ref{algdual}.

\begin{lemma}\label{mixed}
The mixed group $\HW^*(L_i,K_j)$ is zero for $i\ne j$ and is $\kk p_i$ in degree zero for $i=j$, where $p_i$ is a chosen primitive generator at the transverse intersection $c_i$. As a right module the minimal model of $\HW^*(\LL,K_i)$ is the augmentation module $S_i$.
\end{lemma}
\begin{proof}
The two families go to disjoint sets of ends. Wrap $L_i$ by a flow supported on the inner collars, fixed in the compact region containing the mixed intersections. No new intersections occur. The deformation maps are isomorphisms because there are no mixed end coincidences. Formula~\eqref{maslov} gives the degree. For the action of a nonidentity inward path, the only possible nonzero case on these spaces is a loop. Its relative class is nonempty, whereas the mixed generator represents the constant path at the zero when the endpoints are closed to the centers. The triangle boundary therefore excludes this action. Equivalently the integral of $\re\alpha$ would have to vanish on the loop. Higher module operations vanish on the minimal model by degree.
\end{proof}

Let $a:j\to i$ be an elementary inward arrow, $b:i\to j$ an elementary outward arrow. Use the same letters for primitive generators of the corresponding Floer lines. We have $|a|=|p_i|=0$, $|b|=1$. The adjacent products in
\begin{equation}\label{triple}
         L_j\xrightarrow{a}L_i\xrightarrow{p_i}K_i
                          \xrightarrow{b}K_j
\end{equation}
vanish by Lemma~\ref{mixed} and degree. The triple Massey product $\langle b,p_i,a\rangle$ has no indeterminacy. Indeed the possible terms are
\[
           \HW^0(L_i,K_j)\,a\ +\ b\,\HW^{-1}(L_j,K_i)=0.
\]
This includes $i=j$. We may compute the coefficient of $p_j$ in this product before localization as follows.

\begin{lemma}\label{reps}
Choose positive wrapping times $w,v$ slightly greater than the lengths of $a,b$, respectively. The four objects in travel order can be represented in the directed category used to define $\W(X)$ by
\[
                   L_j^w,\quad L_i,\quad K_i^v,\quad K_j .
\]
Transport the four chosen generators to these representatives. Then the Massey product in \eqref{triple} is the image of the ordinary quadrilateral operation on these representatives.
\end{lemma}
\begin{proof}
Choose regular times and representatives as in Lemma~\ref{finite}. The inner and outer Hamiltonians can be taken independently, with the outer motion of the $K$ arcs supported away from the inner ends, and conversely. The compact graph perturbations are arbitrarily small. Thus each mixed pair still meets once if the indices agree, and is disjoint otherwise. Choose both minima away from the centers and use small generic displacements. This makes the mixed corners and core intersections distinct even when $i=j$, and avoids triple intersections when we include the original arcs below. The differentials vanish by Lemma~\ref{finite} and the mixed calculation. The adjacent products already vanish on these complexes by degree and by the same relative-path test.

Use the order $L_j^w>L_i>K_i^v>K_j$. Include $L_j$ and $K_i$ if needed, each below its own push, and invert the continuations $L_j^w\to L_j$ and $K_i^v\to K_i$. For $i=j$ the two required relations already belong to this list. For $i\ne j$ these additional relations are compatible with the list, and we choose regular displacements for the whole family. In the construction following Definition~\ref{def:signed} we may take these pushes as the first steps in the two sequences. In each case the continuation to the original object becomes an isomorphism after localization.

The classes in $\HF(L_j^w,L_i)$ and $\HF(K_i^v,K_j)$ enter their respective source direct limits and remain primitive by Lemma~\ref{persist}. Postcomposition with $K_i^v\to K_i$ identifies $\HF(L_i,K_i^v)$ with $\HF(L_i,K_i)$ by deformation, since the mixed ends stay disjoint throughout. The same disjointness identifies the output line $\HF(L_j^w,K_j)$ with the line of $p_j$.

For Lemma~\ref{reverse} we use a second list, ordered $K_i^v>K_j>L_j^w>L_i$. In this order postcomposition with $L_j^w\to L_j$ gives the corresponding comparison on the reverse mixed input. Keep the two finite lists on separate copies and put the later rows above both lists. For two copies $C_1,C_2$ of an original arc take a common later push $C^+$ by the same isotopy from either copy. Include both continuations $u_k:C^+\to C_k$ among the classes inverted. Then $u_2u_1^{-1}$ identifies the two copies in cohomology. We transport the gradings and the lifts of $\chi$ from Lemma~\ref{edgeweight} along the same isotopies. The comparison thus preserves the edge grading, since the continuation classes and their inverses have weight zero. Among positive inward words only $a$ has weight $\mathbf e_a$, and the analogous assertion holds for each outward arrow. Each nonzero mixed group also has rank one. Consequently the comparison identifies all four integral lines up to signs, even for parallel arrows of equal length. We make these comparisons over $\Z$ before extending scalars and taking a minimal model. There are finitely many elementary arrows, so all the required lists can be included at once.

The image of a Massey product under the localization functor lies in the Massey product of the images. In the present case the source defining system uses zero adjacent null homotopies. The arity-two functor equations make the binary functor terms null homotopies for the adjacent target products. The arity-three equation then equates the image of the source ternary operation to the target ternary operation corrected by those two null homotopies, modulo a differential. Changing either null homotopy changes the result by the indicated indeterminacy, which is zero.

To check invariance under replacement by an isomorphic object in cohomology, pass to a minimal model containing both objects. For example, replace $L_i$ by a copy $L_i'$ with degree-zero isomorphism $u:L_i'\to L_i$ and put $a'=u^{-1}a$. The arity-four identity on $(b,p_i,u,a')$ compares $\mu_3(b,p_i,a)$ and $\mu_3(b,p_i u,a')$ up to sign. The term with $bp_i$ vanishes, and the other terms factor through $b\,\HW^{-1}(L_j,K_i)$ or $\HW^0(L_i',K_j)\,a'$, both zero. Inserting an isomorphism at the other middle object gives the same two indeterminacy spaces after transport. At an endpoint the same identity compares composition of the triple product with the isomorphism to the triple product with the endpoint map composed. The remaining terms contain either a zero adjacent product or a term of the transported indeterminacy. Lemma~\ref{lem:sign} ensures the functor equations remain valid for the regraded operations. We allow the overall sign of the Massey convention in the coefficient below.
\end{proof}

\subsection{The mixed quadrilateral}\label{sec:quad}
\begin{figure}[t]
\centering
\begin{tikzpicture}[>=Stealth,scale=1.03]
\fill[mist] (0,0)--(0,2.05)..controls (1.62,1.33) and (4.15,1.64)..(4.15,.78)--(4.15,-2.05)..controls (2.53,-1.33) and (0,-1.64)..(0,-.78)--cycle;
\draw[gray!60,dashed](-.24,0)--(4.39,0);
\draw[gray!70,->] (2.93,0)--(1.38,0);
\draw[sea,very thick] (0,0)--(0,2.36);
\draw[sea,very thick] (4.15,0)--(4.15,.78)..controls (4.15,1.64) and (1.62,1.33)..(0,2.05)--(-.35,2.23);
\draw[rust,very thick] (0,0)--(0,-.78)..controls (0,-1.64) and (2.53,-1.33)..(4.15,-2.05)--(4.5,-2.23);
\draw[rust,very thick] (4.15,0)--(4.15,-2.36);
\draw[sea,very thick,->] (0,1.54)--(0,.67);
\draw[rust,very thick,->] (4.15,-1.68)--(4.15,-.74);
\foreach \x/\y in {0/0,4.15/0,0/2.05,4.15/-2.05}{\fill[ink](\x,\y) circle(2.3pt);}
\node[left] at (-.12,0){$p_i$};\node[right] at (4.27,0){$p_j$};
\node[left] at (-.23,1.96){$a$};\node[right] at (4.36,-1.92){$b$};
\node[sea,left] at (-.1,1){$L_i$};
\node[sea] at (2.6,1.95){$L_j^w$};
\node[rust,right] at (4.24,-1.17){$K_j$};
\node[rust] at (1.63,-1.95){$K_i^v$};
\node[ink] at (2.08,.48){\small elementary interval};
\end{tikzpicture}
\caption{The lifted band after wrapping. We draw it in the primitive coordinate, which doubles the angles at $p_i$ and $p_j$. Both are convex corners on the surface. The vertical sides are slightly displaced in the compact part if required for transversality.}
\label{fig:quad}
\end{figure}
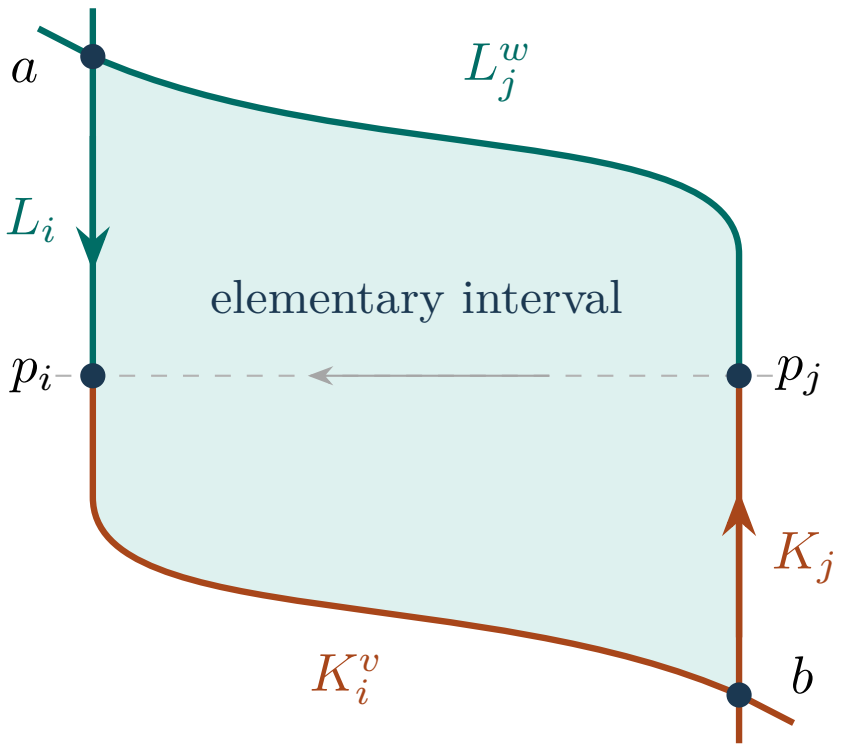

We compute the operation on the finite representatives of Lemma~\ref{reps}. The band of an elementary edge determines the four sides in Figure~\ref{fig:quad}.

\begin{proposition}\label{quad}
For primitive choices of the generators there are signs $\epsilon_a\in\{1,-1\}$ such that
\begin{equation}\label{delta}
                   \langle b,p_i,a\rangle =
                     \begin{cases}
                       \epsilon_a p_j& b=\bar a,\\
                       0& b\ne\bar a .
                     \end{cases}
\end{equation}
\end{proposition}
\begin{proof}
Close each side to the zero on its original arc, tracing the wrapping where needed. Lemma~\ref{bands} identifies the path for $a$ with the elementary interval from $c_j$ to $c_i$, and the path for $b$ with the inverse of the interval for $\bar b$. A disk implies equality of the two inward relative words. These are individual edges of $G$, hence they agree precisely when $b=\bar a$. This argument distinguishes even parallel arrows of the same length.

\smallskip
\noindent\emph{Existence of a region.}
Choose a matching interval of length $d=s-t$, with $s>t$ representing $j,i$ respectively. Work with a lift of the band of Lemma~\ref{bands} to the universal cover. In the primitive coordinate keep the two cores fixed initially. On the inner end the moving half of $L_j^w$ is the right boundary of the band and travels left. On the outer end the moving half of $K_i^v$ is the left boundary and travels right. The widths of the two portions, measured horizontally, are
\[
                  d-w \psi_{\rm in}(p),\qquad d-v \psi_{\rm out}(p).
\]
Choose $w,v>d$ regular, with $d/w,d/v$ in the strictly increasing part of the respective speed profiles. Each width first vanishes at the selected intersection and has nonzero derivative there. Cutting off the band at these tips produces a disk. In positive boundary order the sides are $L_j^w,L_i,K_i^v,K_j$. At the two centers the angles are $\pi/2$ in smooth surface coordinates. The crossings at the tips are also convex. For this initial picture take end speeds vanishing on the compact core and rising smoothly to one. Now add arbitrarily small compact perturbations as in Lemma~\ref{reps}, taking the initial end speed there to be the small constant $c$ of Lemma~\ref{finite}. This changes the selected compact segments by a small $C^1$ perturbation, and the four transverse corners persist. See Figure~\ref{fig:quad}.

\smallskip
\noindent\emph{The four lifted curves.}
We check that no other portion of a selected lifted curve enters this disk, including in the case of two feet on one boundary component. In the lift, the two centers are distinct because their primitive values differ by $d>0$. Before the small compact displacements the interior of the band meets none of the four chosen lifted boundary curves. On the compact portion this follows from their constant real parts $t,s$ on the respective halves. On the top collar the moving half has real part $s-w\psi_{\rm in}(p)$ and the fixed half has real part $t$. For each lifted thimble the second half starts on the other sheet of its branch pair. On this collar it has the same real coordinate as the corresponding first half, on a distinct sheet over the half-plane. It cannot enter the band. After the first meeting, the two continued sides lie beyond the tip of the disk. The analogous statement at the bottom follows with $t+v\psi_{\rm out}(p)$ and $s$. Only the selected lifts of the curves matter. On a compact part away from the corners disjoint compact segments stay separated under the small perturbations. Near the corners transversality gives the same conclusion locally. Thus no extension of the four lifted sides enters the interior of the disk. This applies to an elementary loop as well.

\smallskip
\noindent\emph{The conformal quadrilateral.}
For this count choose a fixed compatible complex structure of contact type near infinity. In disjoint neighborhoods of the four downstairs crossings make the two boundary curves the coordinate axes in an oriented complex chart. This is possible by simultaneous straightening of two transverse curves and interpolation of compatible structures. If $i=j$ the small perturbations separate the two mixed crossings before making this choice. In real dimension two the resulting complex structure is integrable. The Riemann mapping theorem gives a holomorphic quadrilateral onto the disk bounded by the selected segments upstairs, with domain modulus determined by its four corners. It descends to a map on the surface.

To prove uniqueness fix a lift of the output. Since the curves are embedded intervals, any two boundary paths along one curve between the specified corners are homotopic on it with endpoints fixed. Successive lifting therefore gives the same four lifted corners and the same four lifted lines for any competing map. The universal cover is topologically a plane. Away from those lines the degree of any competing map equals the winding number of the simple boundary already constructed. It is one inside the bounded region and zero outside. Positivity of local multiplicities and openness imply that the interior maps into this region. No boundary point maps into its interior, by the preceding paragraph. Hence the map is proper over the region and has degree one there. This proves uniqueness up to reparametrization, including when the projected boundary has self-intersections.

\smallskip
\noindent\emph{Regularity and the sign.}
We include the regularity check for this instance of the polygon calculation of \cite[\S4]{AAEKO}. Call the uniformizing map $u$. In the half-disk coordinate $z$ near each marked point, $u$ has a nonzero leading term of order $z^{1/2}$ in the straightened target chart after translation. Indeed squaring the chart coordinate sends the chosen quadrant to a half-plane. The composed conformal map extends by reflection across the real axis with nonzero derivative. This expansion gives the usual exponential convergence in a strip-like end.

Represent variations of the domain modulus by Beltrami differentials supported off the ends. For a vector in the kernel of the universal linearization pull its map component back by $(\dd u)^{-1}$ to obtain a vector field $V$ on the punctured disk, tangent to the boundary. In the straightened end the map variation is holomorphic with boundary on the two tangent axes and decays. Reflection in the two axes, or the change of variable $z=\zeta^2$, gives order at least $|z|^{1/2}$. As $\dd u$ has order $|z|^{-1/2}$, $V$ extends across the puncture and vanishes there. Equivalently, its local holomorphic extension is obtained by reflecting the real boundary values of $V$.

The pulled back linearized equation says that the domain variation is the infinitesimal reparametrization given by $V$, up to sign. Its class in the tangent space of the moduli of four-marked disks therefore vanishes. In a slice the modulus variation is zero. Now $V$ is holomorphic, boundary tangent and fixes four boundary points, hence is zero. The universal index is zero since $|a|+|p_i|+|b|-1=|p_j|$, with the one real modulus included. The linearized operator is surjective. Thus this isolated map induces an isomorphism of integral lines
\[
                    o_b\otimes o_{p_i}\otimes o_a
                           \longrightarrow o_{p_j}
\]
up to the suspensions in the operation. Evaluating on the four chosen generators and including \eqref{twistsign} gives the sign $\epsilon_a$.

\smallskip
\noindent\emph{Passage to coherent data.}
No nonconstant strip can break at the selected corners, by the distinct words in Lemma~\ref{finite} and the uniqueness of each mixed intersection. In either triangle splitting the diagonal would be a mixed intersection. It would have to carry the nonzero weight $\mathbf e_a$ or $-\mathbf e_a$, whereas every mixed generator has weight zero. This excludes a split even before imposing an index condition. Exactness excludes nonconstant spheres and boundary bubbles on a single arc. Constant components cannot provide any further stable degeneration. A stable splitting with four marked ends and no bubbles would already contain one of the two excluded diagonals. The curves in this finite list are cylindrical and pairwise disjoint at infinity. We fix the same contact type data outside a common compact set for all domains and their degenerations. The maximum principle then gives a uniform compact region for the disks throughout the perturbation. Thus compactness, together with regularity, preserves the count on choosing sufficiently small generic coherent perturbations. Concretely one can start with this same almost complex structure on all domains of this finite list, perturb first the strips, then the triangles, and finally extend their gluing data over the quadrilateral domains. A sequence of additional solutions for perturbations tending to zero would limit either to an excluded breaking or to the regular solution just counted, contradicting local uniqueness. Lemma~\ref{reps} finishes the proof.
\end{proof}

\begin{proof}[Completion of the proof of Theorem~B]
\leavevmode\phantomsection\label{finishB}%
In the chosen strictly unital minimal model a degree-one $b:K_i\to K_j$ gives a closed degree-one map of the two restricted modules. A cochain on $r$ suspended nonunit inputs of $A$ between these modules has degree $r$, so only the one-input term can occur. On $p_i\otimes sa$ it is $\mu_3(b,p_i,a)$ up to the suspension sign, by insertion of $b$ in the restricted right Yoneda functor. We give the sign convention for all components in Section~\ref{sec:geoD}. Since the adjacent products and the indeterminacy vanish, the coefficient is the one computed in \eqref{delta} up to sign.

In the normalized bar resolution this cochain is a functional on $1_iJ1_j$. Closedness means that it vanishes on $1_iJ^2 1_j$, and the augmentation actions make every degree-zero coboundary on $J$ vanish. Thus it pairs with the arrows from $j$ to $i$ in Proposition~\ref{algdual}. Formula~\eqref{delta} makes the map on degree-one generators a signed permutation matrix, including parallel arrows and loops. Fix the signs of the inward arrows and the $p_i$. We may then fix the sign of each $b$ so that its Yoneda image is the dual of $\bar b$, and use the corresponding product basis of Proposition~\ref{wrap} for longer outward paths. This normalization is made only for this direction of Yoneda.

On cohomology the restricted Yoneda functor preserves products and identities. Proposition~\ref{wrap} for the outer ends identifies all its source morphisms with products of elementary outward arrows subject to the reversed relations. Proposition~\ref{algdual} gives the multiplicative basis $[F_t]$ with the same multiplication on the target, generated in degree one. We obtain \eqref{yiso} in every degree. In particular the induced map on each morphism complex is a quasi-isomorphism.
\end{proof}

\begin{remark}\label{nongeneration}
The Yoneda conclusion concerns the subcategory on the $K_i$ inside the module category of $A$. The simples have infinite projective dimension by Corollary~\ref{dims}. Hence the $K_i$ cannot belong to the split-closed triangulated subcategory generated by the $L_i$. If they did, the restricted modules would be perfect, contradicting their nonzero Ext groups against the finite sum of simples in arbitrarily high degrees.
\end{remark}

\subsection{The reverse map and completion}\label{sec:comp}
We retain the cohomological grading determined by the mixed intersections. Thus $B^-$ is $A^-$ with zero differential and cohomological degree equal to path length. The modules and functors are uncompleted. Completion enters through ordinary Hom from a direct-sum resolution, as in other instances of double Koszul duality in Floer theory \cite[p.~36]{EL}.

Compare the local finiteness hypothesis in the Adams-graded setting of \cite[Theorem 2.4]{LPWZ}. For finite-dimensional weight spaces $M_n$, the unrestricted dual of $\bigoplus_{n\ge0}M_n$ is $\prod_{n\ge0}M_n^*$. This differs from $\bigoplus_{n\ge0}M_n^*$ in any cohomological degree with infinitely many nonzero weights.

By Corollary~\ref{bothformal} and Proposition~\ref{wrap}, the outer part of the mixed minimal model is $B^-$ in the bases of Theorem~B. The same formal model occurs on the derived endomorphism side. The complexes $R_i$ of Proposition~\ref{algdual} are bounded above and projective in each degree. Sending reversed strings to $F_t$ defines a dg functor from $B^-$ to these resolutions by \eqref{deletion}--\eqref{signadd}. Postcomposition with the target augmentations gives the multiplicative Ext bases.

Set

\[
     T_i=\HW^*(\K,L_i),\qquad T=\bigoplus_i T_i,
\]
regarded as the resulting minimal right modules. As in Lemma~\ref{mixed}, each $T_i$ is one-dimensional at vertex $i$ and zero at all other vertices. Choose a primitive generator $q_i$ at $i$. Its degree is one by \eqref{maslov} with the order reversed. The module operations with $r\ge1$ nonunit inputs vanish. Indeed those inputs have total degree at least $r$, and the operation has degree $1-r$. The output would have degree at least two. Thus $T$ is the augmentation module with all generators in degree one.

\begin{proposition}\label{bar}
With the product coming from composition,
\[
     H^*\operatorname{RHom}_{B^-}(T,T)
           \ \cong\ \prod_{n\ge0} A_n
           \ =\ \widehat A
\]
in degree zero, with no other cohomology. Here $A_n$ is the span of the paths with $n$ elementary arrows of $A$.
\end{proposition}
\begin{proof}
Use the normalized relative bar resolution over $E$ with augmentation ideal $B^-_+$. Its terms are $T\otimes_E(sB^-_+)^{\otimes r}\otimes_E B^-$. The direct sum over $r$ has the increasing filtration by the number of inputs, with free relative subquotients. Section~\ref{sec:cobars} gives the contraction and the comparison of products for this resolution. After applying $\Hom_{B^-}(-,T)$, a cochain dual to a list of $r$ nonempty permitted $B^-$ paths of total arrow length $n$ has degree $r-n$, since each $q_i$ has degree one. Only adjacent-block multiplications remain in the bar differential. The two end terms vanish by augmentation. We order tensors as written from the module to the free factor, so the arrow sequence is in algebra order.

Fix an underlying composable word of $n\ge1$ elementary $B^-$ arrows in this order, allowing forbidden joins. A basis cochain $c_S$ corresponds to a set of cuts $S\subset\{1,\dots,n-1\}$. All forbidden joins must be cut and every permitted join is optional. Write $U$ for the set of uncut positions. With the suspension convention of Lemma~\ref{lem:sign}, the dual differential is
\begin{equation}\label{cuts}
           d c_S=\sum_{j\in U}(-1)^{\#\{k\in U:k>j\}}\,
                               c_{S\cup\{j\}} .
\end{equation}
To see this, write $p$ for the number of old cuts strictly before the new cut $j$. The operation $b_2$ that removes the cut in the chain complex contributes the degree of the first of the two merged blocks to the sign exponent. Passing preceding suspended blocks adds their lengths minus their number. These contributions sum to $j-p$. Passing $q_i$ adds one and the Hom differential $d f=-(-1)^{|f|}f\partial$ adds $1+r-n$. Modulo two the total is $j-p+r-n$. As $|U|=n-r$ and there are $j-1-p$ uncut positions before $j$, this is the exponent in \eqref{cuts}.

For example, on a word of three arrows with both joins permitted,
\[
 d c_{\varnothing}=-c_{\{1\}}+c_{\{2\}},\qquad
 d c_{\{1\}}=d c_{\{2\}}=c_{\{1,2\}} .
\]
In general the two orders of inserting different cuts have opposite signs. If there is an optional position, let $j_*$ be the largest such position. Set $H(c_S)=c_{S\setminus\{j_*\}}$ if $j_*\in S$, and set $H(c_S)=0$ otherwise. Inserting $j_*$ always has sign $+1$, and changing its status reverses the sign at every smaller uncut position. Thus $dH+Hd=1$. If there is no optional position, just one cochain survives, in degree zero. This also holds for the empty word at each vertex. The surviving words are exactly forbidden strings of $B^-$, hence the permitted paths of $A$ after reversal. For right modules the product is the bar diagonal on two consecutive lists read in the corresponding order. The surviving cochains and the individual suspended arrow inputs all have degree zero. Their concatenation therefore has no interchange sign. It vanishes in cohomology if the underlying concatenated dual word has an optional position.

Hom out of the direct sum takes a product over these finite word complexes. The contractions preserve the underlying word, so their product contracts the entire product of the complexes with optional cuts. On the remaining factors each output coefficient of a product is a finite sum, indexed by the splits of its word into two consecutive parts. In degree zero there is no bound on $n$, since $r=n$ on every surviving word. This proves the product formula with completion. In contrast, for the ordinary algebra $A$ the analogous dual cochain has degree $r$, which explains why a fixed Ext degree in Theorem~B receives only one surviving path length.
\end{proof}

\begin{lemma}\label{reverse}
Under Proposition~\ref{bar}, the reverse restricted Yoneda map
\[
                              \rho:A\longrightarrow\widehat A
\]
fixes the vertex idempotents. In the edge-graded model it satisfies, for each elementary arrow $a$,
\[
                    \rho(a)=\delta_a a,\qquad \delta_a\in\{1,-1\}.
\]

In particular there are no higher-length terms in the image of an arrow.
\end{lemma}
\begin{proof}
An elementary arrow $a:L_j\to L_i$ gives a degree-zero morphism of the restricted modules. On a normalized bar input with initial vector $q_j$ and outer paths $b_1,\ldots,b_m$, its coefficient is, up to the suspension sign of Section~\ref{sec:geoD}, the coefficient of $q_i$ in the corresponding mixed operation with $a$ inserted at the output end. By Lemma~\ref{edgeweight}, a nonzero term requires
\[
                \mathbf e_a+\sum_{h=1}^m \wt(b_h)=0 .
\]
Each $\wt(b_h)$ is the negative of a sum of basis vectors, with at least one summand because the bar inputs are nonunits. Hence $m=1$ and $b_1=\bar a$. Put $b=\bar a$. In particular even on a loop there is no constant component. The coefficient at this single arrow is the coefficient, up to sign, of $q_i$ in
\[
                         \langle a,q_j,b\rangle .
\]
The adjacent products vanish by degree or the relative-path test. The indeterminacy is
\[
                    a\,\HW^1(K_i,L_j)+\HW^0(K_j,L_i)\,b=0 .
\]
The second summand is zero by the degree of the reverse mixed group. The first can be nonzero only for $i=j$, in which case $a q_j$ has weight $\mathbf e_a$ and the only possible output $q_i$ has weight zero.

Take the second list of Lemma~\ref{reps}, now ordered as $K_i^v>K_j>L_j^w>L_i$. In the disk of Proposition~\ref{quad} move the output marking by two corners to the mixed intersection near $c_i$. The first two inputs now give a potential mixed diagonal of weight $-\mathbf e_a$ and the last two one of weight $\mathbf e_a$. Both are excluded. For the same fixed complex structure, rotation of the markings preserves the uniqueness argument and the kernel calculation. The universal index is again zero, since
\[
                  |b|+|q_j|+|a|-1=1=|q_i|.
\]
The compactness and perturbation argument of Proposition~\ref{quad} therefore gives a single regular disk in this order as well. By the comparison of the two lists its coefficient in the prescribed primitive bases is $\pm1$. The cochain supported on $\bar a$ survives in Proposition~\ref{bar}, giving $\rho(a)=\delta_a a$. We have counted the disk with each output separately, so no cyclic symmetry of the wrapped category or relation between $\delta_a$ and $\epsilon_a$ is required.
\end{proof}

\begin{proof}[Completion of the proof of Theorem~C]
\leavevmode\phantomsection\label{finishC}%
The map $\rho$ preserves products on cohomology. Lemma~\ref{reverse} therefore determines its value on each permitted word. It multiplies the word by the product of the signs of its arrows. These scalings define an automorphism on every homogeneous component and preserve the monomial relations. Extending componentwise gives a continuous automorphism $\widehat\rho$ of $\widehat A$ under the identification of Proposition~\ref{bar}. We have
\[
                   A\ \xrightarrow{\ \iota\ }\ \widehat A\
                       \xrightarrow{\ \widehat\rho\ }\ \widehat A ,
                   \qquad \rho=\widehat\rho\circ\iota,
\]
where $\iota$ includes finite sums in formal series. Thus the image as a subalgebra is exactly the set of finite sums of words. It is dense for the order filtration, and the map is injective. For properness let $c$ be the positive cycle going once around any inner circle, based at a specified foot. Every $c^n$ is permitted. The series $\sum_{n\ge1}c^n$ lies outside $\iota(A)$, so its image under $\widehat\rho$ lies outside $\rho(A)$. This argument applies also to uncountable coefficient fields.

Finally write $\ell_{\min},\ell_{\max}$ for the smallest and largest of the finitely many positive elementary lengths. For a path of $n$ arrows,
\[
                     n\ell_{\min}\ \le\ \ell\ \le\ n\ell_{\max}.
\]
Thus cutting off by the trajectory energy and cutting off by arrow count define the same completion. For an inward path ending at $D_g v_j$ and starting at $v_i$ one has $\ell=s_i-s_j+g$. Thus the numerical deck displacement differs from $\ell$ by a bounded endpoint term. The completed algebra is a derived endomorphism algebra of restricted modules. The ordinary wrapped morphisms of the $L_i$ still have finite support.
\end{proof}

\subsection{Winding on double covers}\label{sec:examples}
Fix $m\ge1$ and let $\xi_0,\ldots,\xi_{m-1}$ be distinct points on the unit circle in clockwise order. Consider
\begin{equation}\label{hyp}
          X_m=\{(z,y)\in\C^*\times\C : y^2=\textstyle\prod_{i=0}^{m-1}(z-\xi_i)\},
             \qquad f(z,y)=z .
\end{equation}
There are two unramified points over zero in the compactification, so the period group is $\Z$. At infinity there are two points for even $m$ and one of ramification index two for odd $m$. Riemann--Hurwitz gives
\[
                g(\overline X_m)=\left\lfloor\frac{m-1}{2}\right\rfloor .
\]
Thus $X_m$ has four punctures in the even case and three in the odd case. The cover over the open unit disk splits into two sheets, denoted $x,y$ as labels. Every branch point meets both sheets. With indices modulo $m$ the arrows of $A$ are
\[
              x_i,y_i:i\longrightarrow i+1,\qquad
              x_{i+1}y_i=y_{i+1}x_i=0.
\]
The dual has arrows $\bar x_i,\bar y_i:i+1\to i$ and relations
\[
              \bar x_i\bar x_{i+1}=\bar y_i\bar y_{i+1}=0 .
\]
A permitted dual path alternates the two original sheet labels. After one circuit the label returns for even $m$ and switches for odd $m$. This recovers the number of outer ends directly from the algebra. The labels here refer to the reversed inward trajectories. A fixed outer sheet need not have a constant inward label.

\begin{figure}[ht]
\centering
\begin{tikzpicture}[>=Stealth,scale=.96]
\foreach \x/\dir/\col/\lab in {0/1/sea/{Inward algebra},6/-1/rust/{Outward algebra}}{
\begin{scope}[xshift=\x cm]
\coordinate (P0) at (0,1.55);
\coordinate (P1) at (1.63,-.98);
\coordinate (P2) at (-1.63,-.98);
\foreach \p in {0,1,2}\node[circle,draw=ink,fill=white,inner sep=3.3pt] (V\p) at (P\p) {$\p$};
\foreach \p/\q/\side in {0/1/above right,1/2/below,2/0/above left}{
\ifnum\dir=1
\draw[->,\col,thick] (V\p) to[bend left=19] node[midway,\side] {\small $x_{\p}$} (V\q);
\draw[->,ink] (V\p) to[bend right=9] (V\q);
\else
\draw[<-,\col,thick] (V\p) to[bend left=19] node[midway,\side] {\small $\bar x_{\p}$} (V\q);
\draw[<-,ink] (V\p) to[bend right=9] (V\q);
\fi}
\node at (0,-2.1){\small\lab};
\end{scope}}
\end{tikzpicture}
\caption{The case $m=3$. The inner arrows of each drawing are $y_i$ and $\bar y_i$. On the left one keeps the color. On the right one changes color at every step.}
\label{fig:ell}
\end{figure}
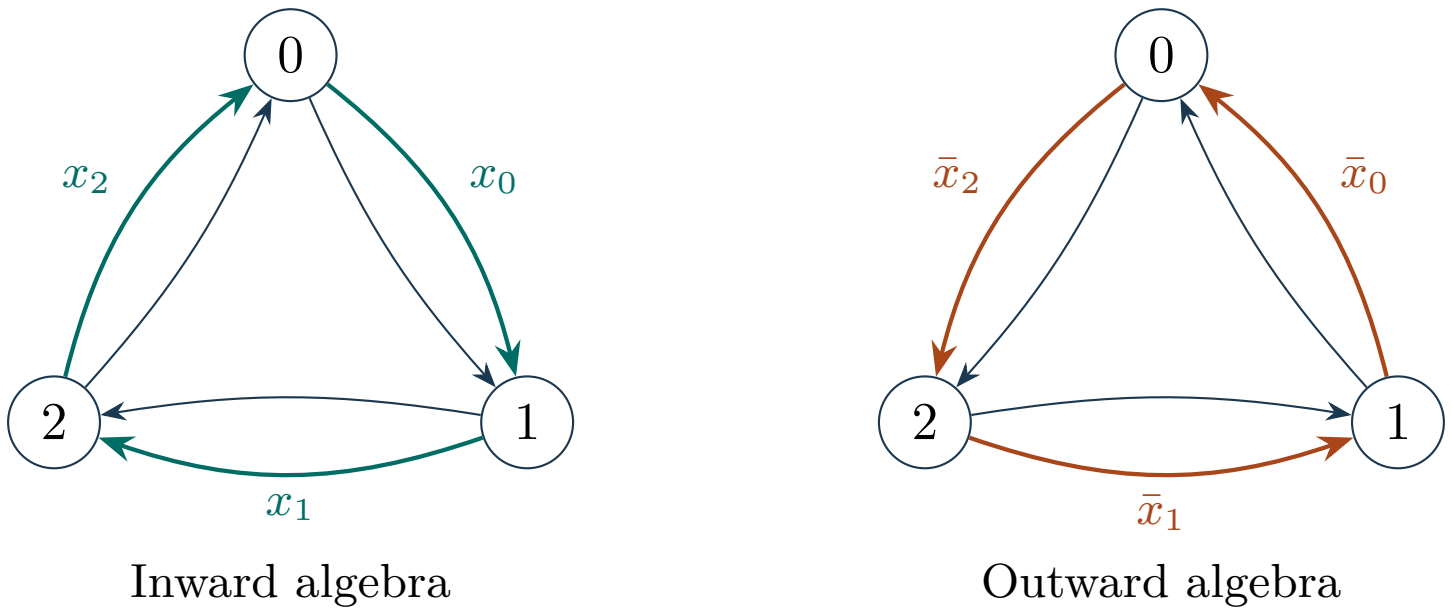

For $m=1$ we recover the pair of pants, with algebras
\[
                \kk[x,y]/(xy),\qquad
                \kk\langle\bar x,\bar y\rangle/(\bar x^2,\bar y^2).
\]
Theorem~C gives $\kk[[x,y]]/(xy)$ in the reverse derived endomorphism calculation. The first algebra above is the wrapped calculation of \cite[(3.1)--(3.2)]{Au}. Proposition~\ref{quad} pairs $\bar x$ with the first winding $x$ and $\bar y$ with the first winding $y$. A small sign check comes from the forbidden pair $(x,y)$ in travel order. The product of its two terminal deletions, starting with the deletion of $y$, has coefficient $(-1)(+1)=-1$ at $n=2$. This is exactly the length-two coefficient of \eqref{deletion}.

For the three cube roots of unity in clockwise order, \eqref{hyp} is $y^2=z^3-1$ on a three-punctured elliptic curve. Here a single elementary arrow has length $1/3$. The path $x_2 x_1 x_0$ has winding one and arrow degree three, while on the dual side $\bar y_0\bar x_1\bar y_2$ has cohomological degree three and goes from one outer foot at vertex $0$ to the other. It takes six steps to return to the original foot. In particular, if $i,j\in\Z/3$ then for $n>0$
\[
 \dim\Ext_A^n(S_i,S_j)=
        \begin{cases}2& j=i-n\pmod{3},\\0&\text{otherwise}.\end{cases}
\]
This is an elliptic \emph{source}. The periods of its logarithmic differential have rank one.

\section{Koszul duality and descent}\label{sec:deck}

With both endpoint lifts fixed, the two restricted Yoneda functors are quasi-equivalences. The asymmetry between Theorems~B and~C arises on passing to the orbit. We first construct the bar projections from the graded path presentations and then identify the geometric functors by the two counts of the mixed quadrilateral.

\subsection{Lifting the mixed operations}\label{sec:mixedlift}

Denote the set of critical lifts by $\widehat Z$. Write $i(v)$ for the vertex under $v\in\widehat Z$ and recall $s(D_gv)=s(v)-g$. Use the minimal model $\M$ of Lemma~\ref{edgeweight}. From the lattice $\Lambda$ of edge counts we obtain the homomorphism
\[
                \lambda_\ell:\Lambda\to\R,\qquad
                \lambda_\ell(\mathbf e_a)=\ell_a .
\]
For an inward word its value is the drop of the primitive, and for an outward word it is minus the rise. Centers and identities have displacement zero. Thus on a homogeneous morphism between copies of $i$ and $j$ the displacement belongs to $s_i-s_j+\Gamma$.

Put two objects $L_v,K_v$ over each $v\in\widehat Z$. For $C,C'\in\{L,K\}$ define
\begin{equation}\label{liftmix}
 \widetilde\M(C_v,C'_w)=
 \bigoplus_{\lambda_\ell(\gamma)=s(v)-s(w)}
      \M(C_{i(v)},C'_{i(w)})_{\gamma}.
\end{equation}
Use the operations of $\M$ on composable lifts. For a consecutive block of inputs all nonzero outputs have the prescribed sum of displacements. The target vertex and its value fix its lift uniquely. Every term of an $A_\infty$-identity therefore lifts with the given intermediate objects. This argument is valid when several different vertices have a lift at the same real value. Translation by $\Gamma$ acts strictly. The direct-sum orbit gives back $\M$ including the mixed operations. We use only an algebraic lift of the Floer model on $X$.

The full subcategories on the $L_v$ and the $K_v$ have zero differentials and only binary products by Corollary~\ref{bothformal}. They identify with
\[
             \U=\F_+(\alpha),\qquad
             \V=\F_+(-\alpha)^{\rm len},
\]
where the superscript gives a reversed path its number of arrows as cohomological degree. For the second category use the primitive $-W$. Its upper half-plane is the original lower half-plane. Throughout, $D_g$ denotes the same deck map of the underlying cover, acting by $+g$ in the coordinate $-W$. The two directed graphs are opposite and have complementary relations.

For a finite convex $I\subset\widehat Z$ write $\U_I=\U|_I$ and $\V_I=\V|_I$. Every composable list of nonidentity pure paths with endpoints in $I$ stays in $I$, even when its product is zero. This holds simultaneously for $\U$ and $\V$. Finiteness for fixed endpoints follows from Lemma~\ref{finitewalk}. In the normalized logarithmic case one can in particular take any finite consecutive block of values.

\subsection{The two cobar categories}\label{sec:cobars}

For an augmented path category $\mathcal C$ used here, write $\mathcal C_+$ for its augmentation ideal. Let $E_v^h$ be the simple right module supported at $v$, on one generator $e_v$ in degree $h$. Write $\D_h(\mathcal C)$ for the dg category of these modules, with normalized bar morphisms. Thus a cochain from $v$ to $w$ has components on
\begin{equation}\label{barends}
  e_v\otimes sx_1\otimes\cdots\otimes sx_r,\qquad
  x_j\in\mathcal C_+(v_j,v_{j-1}),\quad v_0=v,\quad v_r=w,
\end{equation}
with values in $\kk e_w$. Here $s$ on an input means suspension. Include the empty list at $v=w$. A functional on such a basis list has degree $r-\sum |x_j|$. The cochain space takes the product over the lists in each degree. These are the normalized right module maps with the two end actions zero on nonunits. The differential is the dual bar differential. For composition, apply the first cochain to the initial module vector and a prefix, then the second to its value and the remaining suffix, and sum over the cuts. The suffix stays to the right throughout, so this evaluation introduces no interchange sign.

We verify the resolution and the composition rule in these conventions, cf.~\cite[\S\S3.6, 7.4]{Kel}. Adjoin the last free representable to the tensors in \eqref{barends}, taking a direct sum over tensor lengths, and call the resulting right module $P_v$. Besides the internal bar terms, the differential has the last action
\[
 u'\otimes sx\otimes p\longmapsto (-1)^{|u'|}u'\otimes xp ,
\]
where $u'$ includes the initial vector. At each object of evaluation define a degree $-1$ map on basis tensors by
\[
 H(u\otimes p)=
 \begin{cases}
  (-1)^{|u|}u\otimes sp\otimes 1 & \text{if $p$ is a nonempty path},\\
  0 & \text{if $p$ is an identity}.
 \end{cases}
\]
Here $1$ is the identity of the object of evaluation. In $\partial H+H\partial$ the mergers internal to $u$ cancel. For $u=u'\otimes sx$ and $p$ nonempty, merging $sx,sp$ after insertion has sign $(-1)^{|u|+|u'|+|x|}=-1$, cancelling insertion after the old last action. The new last action returns $u\otimes p$. When $p$ is an identity and $u$ has a last suspended letter, the old last action followed by $H$ returns the tensor. This leaves exactly the empty list with identity coefficient as the augmentation summand. Thus $P_v\to E_v^h$ is a quasi-isomorphism. The increasing length filtration has subquotients direct sums of shifted representables, so $P_v$ is homotopically projective.

Postcomposition with $P_w\to E_w^h$ gives a quasi-isomorphism
\[
 \Hom(P_v,P_w)\longrightarrow\Hom(P_v,E_w^h).
\]
It has a section on complexes. Extend a cochain $f$ on the right by evaluating it on all prefixes, leaving the suffix and free coefficient in place. In the Hom differential the terms acting in the suffix, including the last action, cancel because evaluating the prefix changes the preceding degree by $|f|$. All remaining terms merge inside the prefix being evaluated and give the extension of $df$. Composing two such extensions evaluates two successive prefixes. This proves the asserted product rule and identifies the cochain model with ordinary derived Hom, also for infinitely many objects.

For comparison with Proposition~\ref{algdual}, take $\mathcal C=A$ and $h=0$. Map the summand of $R_i$ indexed by the forbidden string $(a_1,\ldots,a_n)$ in travel order to $P_i$ by sending its coefficient $p$ to
\[
 (-1)^{\binom n2}e_i\otimes sa_n\otimes\cdots\otimes sa_1\otimes p .
\]
For $n>0$ all internal mergers vanish and the last action crosses $n-1$ odd letters. Since $\binom n2-\binom{n-1}2=n-1$, this is a chain map lifting the identity of the simple. Evaluating on a prefix of $l$ letters gives the deletion sign $(-1)^{\binom n2-\binom{n-l}2}$ of \eqref{deletion} after comparison with the target resolution. Thus the cochain dual to the list of individual arrows of a forbidden string $t$, in tensor order, represents $[F_t]$.

The common degree $h$ keeps track of the geometric module generators. Under the identification of their coefficient lines, changing $h$ from zero to one changes the sign of the bar differential by passing the initial vector. Multiplication of each degree-$p$ cochain by $(-1)^p$ thus identifies $\D_0(\mathcal C)$ with $\D_1(\mathcal C)$ as dg categories. In particular this common shift does not account for completion.

\begin{lemma}\label{twoprojections}
There are strict dg quasi-equivalences, identity on the labels,
\[
 \Pi_+:\D_0(\U)\longrightarrow\V,\qquad
 \Pi_-:\D_1(\V)\longrightarrow\U .
\]
They commute with deck translation and with restriction to finite convex sets. The same formulas compute the two duals on every such set.
\end{lemma}
\begin{proof}
Expand all paths in \eqref{barends} into elementary arrows. Keep the coefficient of a word only if every input is an arrow and every adjacent join is forbidden in $\mathcal C$. Send this coefficient to the reversed path in the other category. In particular for $x_j:v_j\to v_{j-1}$ the target path runs from $v_0$ to $v_r$ and is written $\bar x_r\cdots\bar x_1$. Retain the empty words. For a surviving word the degree is $r$ in the first calculation and zero in the second. The differential only splits a permitted block, so its image projects to zero. A surviving concatenation has surviving factors, and multiplication on their coefficients is prefix evaluation. A permitted join across the cut in $\mathcal C$ gives a zero product on the reversed side. This proves multiplicativity.

For a fixed nonempty word with $n$ letters let $S$ be its cuts in tensor order, including all forbidden joins. In $\D_1(\V)$ the differential and contraction are those of \eqref{cuts}. For $\D_0(\U)$ the formula instead is
\begin{equation}\label{cutplus}
  d c_S=\sum_{\substack{1\le j<n\\ j\notin S}}
     (-1)^{\#\{k\in S:k>j\}} c_{S\cup\{j\}}.
\end{equation}
Indeed, if $p$ old cuts precede $j$, passing the preceding suspended blocks gives $(-1)^p$. The initial vector has degree zero and merging two blocks has binary sign $+1$. The Hom differential adds $1+r$ to the exponent, with $r=|S|+1$. Thus $p+1+r\equiv |S|-p\pmod 2$, as in \eqref{cutplus}. If $j_*$ is the largest optional cut, remove it when present with coefficient $(-1)^{n-1-j_*}$, and give zero otherwise. Every larger position is forced. The coefficient is therefore the sign for inserting $j_*$, and toggling $j_*$ reverses every smaller insertion sign. This contracts the word complex. The remaining complexes have no optional cut and consist of precisely the projected lines. All constructions use only the word and its ordered cuts. Finiteness between fixed lifts proves the last assertions.
\end{proof}

\subsection{The geometric functors}\label{sec:geoD}

The lifted restricted Yoneda functors have the form
\begin{equation}\label{liftYoneda}
 Y_K:\V\longrightarrow\D_0(\U),\qquad
 Y_L:\U\longrightarrow\D_1(\V).
\end{equation}
Indeed $K_v$ restricts to $E_v^0$ via $p_v$ and $L_v$ to $E_v^1$ via $q_v$, by \eqref{liftmix} and the augmentation calculations in Lemma~\ref{mixed} and Section~\ref{sec:comp}.

We specify the restricted Yoneda maps in the normalized cochain model. The same formulas apply downstairs. Write $\mathbf y$ for a nonempty list of suspended homogeneous inputs in the source of either functor, in composition order, and put $t=|\mathbf y|$. Let $m$ be the initial mixed generator of degree $h$ and $\mathbf x$ a possibly empty list of suspended nonunit inputs in the other pure category. Set
\[
 f_{\mathbf y}(m,\mathbf x)=s^{-1}b(\mathbf y,sm,\mathbf x),
 \qquad g_{\mathbf y}=(-1)^{t+1}f_{\mathbf y}.
\]
Here $b$ consumes the whole list in one suspended operation. The suspended functor component on $\mathbf y$ is $s g_{\mathbf y}$. For one source arrow $y$ and one bar arrow $x$, the exponent from $(s^{-1})^{\otimes 3}$ is $2(|y|-1)+h-1$. Thus
\[
             g_{sy}(m,sx)=(-1)^{|y|+h}\mu_3(y,m,x).
\]
This gives the suspension signs in the two elementary pairings of Sections~\ref{sec:quad} and~\ref{sec:comp}.

To check the functor identity write $\beta$ for the bar coderivation acting on a pure list. The cochain $f_{\mathbf y}$ has degree $t+1$. The initial vector contributes $(-1)^h$ to the bar differential, so
\[
 (df_{\mathbf y})(m,\mathbf x)
          =(-1)^{t+h} f_{\mathbf y}(m,\beta\mathbf x).
\]
In the square of the bar coderivation of the mixed category on $(\mathbf y,sm,\mathbf x)$ the terms internal to $\mathbf x$ have sign $(-1)^{t+h-1}$. The terms involving two mixed operations evaluate successive prefixes of $\mathbf x$, with sign $(-1)^{|\mathbf y'|}$ for passing the preceding part $\mathbf y'$ of $\mathbf y$. A mixed operation with no source input vanishes on normalized lists by the augmentation action and minimality. Taking the component with one output therefore gives
\[
 f_{\beta\mathbf y}
 +\sum_{\mathbf y=\mathbf y'\mathbf y''}
       (-1)^{|\mathbf y'|} f_{\mathbf y'} f_{\mathbf y''}
 -df_{\mathbf y}=0 ,
\]
where both parts of the split are nonempty. Since $\beta$ raises degree by one, this becomes
\[
 g_{\beta\mathbf y}=-dg_{\mathbf y}
   +\sum_{\mathbf y=\mathbf y'\mathbf y''}
       (-1)^{|\mathbf y'|+1}g_{\mathbf y'}g_{\mathbf y''}.
\]
This is the suspended functor equation for the dg target with the prefix composition above. For $\mathbf y=s1$ the empty bar input gives $b_2(s1,sm)=sm$. All higher terms with a unit vanish by strict unitality. The operations, generators and signs lift from the same model downstairs, so both functors commute strictly with deck translation.

\begin{proposition}\label{projY}
Both functors in \eqref{liftYoneda} are $A_\infty$ quasi-equivalences. In the normalization of Theorem~B, $\Pi_+Y_K$ is the identity and $\Pi_-Y_L$ is the strict automorphism multiplying each lifted arrow $a$ by $\delta_a$ from Lemma~\ref{reverse}. These conclusions hold on each finite convex set.
\end{proposition}
\begin{proof}
Let $a:w\to v$ be an inward edge. In both elementary pairings $|y|+h=1$ in the preceding formula. The reversed edge $b:v\to w$ pairs with $a$ by the coefficient of $p_w$ in $-\mu_3(b,p_v,a)$. The three inputs have total displacement zero, so the disk of Proposition~\ref{quad} gives this coefficient at the specified lifts. Likewise the coefficient of $q_v$ in $-\mu_3(a,q_w,b)$ gives the reverse pairing. A different arrow cannot contribute by the individual edge weights. This argument includes an edge whose endpoints project to the same zero, since its positive length separates their lifts. Thus the projected linear components have the stated values on arrows. They preserve products because the projected source and target are minimal, giving the assertion on every path.

There is a further constraint on higher components. On $k$ nonunit outward inputs of total length $n$, the $k$-th component of $Y_K$ takes values in cochain degree $n+1-k$. Every nonzero evaluation on inward bar inputs must cancel the total edge weight, since both module vectors have weight zero. Its inward arguments thus have total length $n$. The projection $\Pi_+$ retains only lists of $n$ elementary letters, of cochain degree $n$. Hence $k=1$. For $\Pi_-Y_L$ the output has degree $1-k$ and the projected target has only degree zero. Strict unitality handles units. This proves the assertions about the composites. Lemma~\ref{twoprojections} now gives the quasi-equivalences. On a convex set all pure bar lists and all pure input lists with the specified endpoints stay in the set, so the same calculation restricts.
\end{proof}

\begin{corollary}\label{windowperf}
On a finite convex set $I$ the first functor in \eqref{liftYoneda} induces an equivalence
\[
       \operatorname{Perf}(\V_I)\simeq\operatorname{Perf}(\U_I).
\]
On the full period cover the simple modules in either functor are not perfect.
\end{corollary}
\begin{proof}
Here $\operatorname{Perf}$ denotes the split-closed triangulated category generated by the representable modules. On $I$ the normalized resolutions of the simples are finite by strict monotonicity. Conversely the powers of the arrow ideal filter each representable by finite sums of shifted simples. The quasi-fully faithful functor therefore gives the stated equivalence after taking twisted complexes and summands.

For either infinite category a perfect module has nonzero derived maps to shifts of the vertex simples at only finitely many vertices. This holds for a representable by evaluation, and is preserved by finite cones, shifts and summands. From any lift there is a permitted path of every length in the opposite family, with vertices escaping every bounded interval. Lemma~\ref{twoprojections} thus gives nonzero maps from each simple to shifts of simples at infinitely many vertices. This proves the claim.
\end{proof}

\subsection{The orbit comparison}\label{sec:desc}
For a pure category or a bar dual with its strict translations, set
\begin{equation}\label{twoorbits}
 \mathcal C_{\oplus}(i,j)=\bigoplus_{g\in\Gamma}\mathcal C(v_i,D_gv_j),
 \qquad
 \mathcal C_{\Pi}(i,j)=\prod_{g\in\Gamma}\mathcal C(v_i,D_gv_j)
\end{equation}
degreewise. Compare the completed orbit construction in \cite[\S4]{NC}. The composition of families $x:i\to j$ and $y:j\to k$ is
\[
                         (yx)_g=\sum_{p+q=g}(D_p y_q)x_p.
\]

\begin{lemma}\label{support}
For each of the above categories and for fixed $i,j$ only finitely many nonzero components have $|s_i-s_j+g|\le T$, for any given bound $T$. The indicated convolutions are well defined.
\end{lemma}
\begin{proof}
An occupied component has a path or a bar list with energy $|s_i-s_j+g|$. The direction is fixed within the given category and is reversed on passing to the bar dual. Lemma~\ref{finitewalk} gives finiteness for an energy bound starting at a fixed lift, in either direction. The absolute displacements add in each contributing term since their signs agree. Each factor thus has energy at most that of the output. This gives only finitely many possibilities, also for an iterated convolution. In particular we use a bound on the support of the components, since an interval can contain infinitely many elements of $\Gamma$.
\end{proof}

\begin{lemma}\label{group}
For $(\mathcal C,h)=(\U,0)$ or $(\V,1)$ there is a dg isomorphism
\begin{equation}\label{groupiso}
            \D_h(\mathcal C_\oplus)
       \ \cong\ \big(\D_h(\mathcal C)\big)_\Pi .
\end{equation}
Under this identification the downstairs restricted Yoneda functor factors through the direct-sum subcategory on the right, by taking the orbit of \eqref{liftYoneda}.
\end{lemma}
\begin{proof}
First fix $i,j$ and a basis list in the normalized bar complex downstairs. In the notation of \eqref{barends}, call the successive vertices $u_0,\ldots,u_r$ and take $u_0=v_i$. The first path has prescribed terminal lift $u_0$, so it has a unique initial lift $u_1$. Continuing gives $u_r=D_g v_j$ for a unique $g$. Conversely a lifted list with this initial module vertex projects to exactly one of the downstairs lists, with all its cuts. Thus the chain lists split as a disjoint union over $g$. The free resolution uses their direct sum. Taking all linear functionals gives the product in \eqref{groupiso}, even when the total number of lists of a given cohomological degree is infinite.

Merging adjacent paths leaves $u_0,u_r$ unchanged. A cut for composition ends its first list at $D_p v_j$ for the corresponding intermediate vertex $j$. Its remaining list is the $D_p$-translate of one starting at $v_j$. Thus prefix evaluation gives exactly the convolution in \eqref{twoorbits}, with no new sign since deck translation has degree zero. This proves the dg assertion.

Finally lift any fixed composable list of pure inputs to a Yoneda component, starting at its chosen source lift. The end lift is determined. All its nonzero evaluations on bar lists must close up to the mixed centers at these two lifts by \eqref{liftmix}. Hence its output is supported in this single endpoint summand. In that summand the component is precisely the lifted operation, with the same sign. Extending multilinearly to finite sums proves the factorization for every component, including the unit.
\end{proof}

\begin{proof}[Proof of Theorem~D]
\leavevmode\phantomsection\label{finishD}%
Proposition~\ref{projY} proves duality on the cover. For descent consider the diagram
\begin{equation}\label{orbitsquare}
\begin{array}{ccccc}
 \U_\oplus &\xrightarrow{\ (Y_L)_\oplus\ }&
     (\D_1(\V))_\oplus &\lhook\joinrel\longrightarrow&
     (\D_1(\V))_\Pi \\[2pt]
 \Big\Vert && \big\downarrow{\scriptstyle (\Pi_-)_\oplus} &&
                     \big\downarrow{\scriptstyle (\Pi_-)_\Pi} \\[2pt]
 A &\xrightarrow{\ \delta\ }& A &\lhook\joinrel\longrightarrow&\U_\Pi .
\end{array}
\end{equation}
Here $\delta$ scales arrows as in Proposition~\ref{projY}. We identify a category on the finite vertex set with its algebra over $E$ when writing this diagram. The left square commutes on all functor components by that proposition. The right square is the inclusion of finite-support cochains, followed vertically by the word projections. Lemma~\ref{group} identifies the top composite with the reverse restricted Yoneda functor downstairs. Both vertical projections are quasi-equivalences, since the word contractions act separately on every summand or factor.

For fixed $i,j,g$ the space $\U(v_i,D_g v_j)$ has finite dimension. Every permitted path in it has the same period length $s_i-s_j+g$. Every bounded range of lengths contains only finitely many paths. Consequently $\U_\Pi$ consists of arbitrary coefficients on the permitted paths, with multiplication by finite sums over decompositions of a path. The inequalities at the end of Section~\ref{sec:comp} identify its product topology with the arrow-adic topology. Thus $\U_\Pi=\widehat A$ and the bottom composite is exactly the map in Theorem~C.

For the other direction interchange $\U,\V$, use $Y_K,\D_0,\Pi_+$ and replace $\delta$ by the identity. For a fixed degree $n>0$ only paths of $n$ elementary arrows occur in $\V$. There are just two such paths from a prescribed lift, and grade zero consists of identities. Thus $\V_\oplus\to\V_\Pi$ is an isomorphism of graded categories. It follows that $(\D_0(\U))_\oplus\to(\D_0(\U))_\Pi$ is a quasi-equivalence, though it need not be surjective on cochains. In the reverse direction the corresponding map has the proper dense image of Theorem~C on cohomology. This completes the comparison.
\end{proof}

For instance, in \eqref{pants} the nonzero terms $\U(0,-m)$ for $m>0$ have bases $x^m,y^m$. Before taking the orbit, each endpoint pair sees just two lines. In the orbit, a morphism uses finitely many of these pairs. In the derived endomorphisms on the reverse side a degree-zero cochain can assign coefficient one to the all-singleton word of $m$ copies of $\bar x$ for \emph{every} $m>0$. It represents $\sum_{m>0}x^m$. This is the precise step at which the series appears.

\subsection{Gradings of vanishing pairs and shifts of objects}\label{sec:height}\label{sec:sheetgrad}\label{sec:objshift}
The formula for $\V$ carries a qualification that matters even for finite covers of small degree. The directed sheet model for $-\alpha$ starts with all common points in degree zero. The mixed model places each elementary outward arrow in degree one. We separate two ways of changing the degrees in the discrete fiber.

For a zero-dimensional vanishing cycle the two points are separate components. Seidel describes the degree at a common point by a difference of gradings and discusses the available grading choices \cite[\S2, Remark 2.1]{Sei}. We first realize the outward degrees by grading the two points separately. We then determine when a deck translation changes these gradings uniformly.
Write $P_v^-$ for the pair of lower sheets at a lift $v$. For a lower sheet $b$ let $B_b^-$ consist of the values of the lifts incident to $b$. Each such value occurs at one point of the boundary on that sheet. As in Lemma~\ref{sol}, $B_b^-$ is locally finite and unbounded in both directions. Consecutive occurrences in increasing order are joined by outward elementary arrows.

\begin{proposition}\label{gradpairs}
One can place graded lines at the two points of each $P_v^-$ so that their directed category, with formal identities, is $\V$. The deck group acts strictly on this category. For an outer circle $O$ of circumference $L_O$ with $m_O$ feet, $D_{L_O}$ changes the degrees on each of its sheets by $-m_O$.

The degree changes for $D_g$ can be made independent of the sheet for every $g$ precisely when there is a group homomorphism $\kappa:\Gamma\to\Z$ with $\kappa(L_O)=m_O$ for every outer circle. In the normalized logarithmic case this means that all ratios $m_O/L_O$ are a common integer.
\end{proposition}
\begin{proof}
For each $b$ choose an increasing bijection $g_b:B_b^-\to\Z$ and place a based line of degree $g_b(s(v))$ at $b\in P_v^-$. Between occurrences of values $s<t$ the corresponding Hom line has degree
\[
                 g_b(t)-g_b(s)=1+\#(B_b^-\cap(s,t)).
\]
This counts the elementary pieces of the outward path. Linear maps compose by matching points, which gives the claimed multiplication. For a deck translation the difference
\[
               g_{D_g b}(s-g)-g_b(s)
\]
is constant in $s\in B_b^-$ since the successor relation is preserved. Sending each basis map to the corresponding translated basis map thus preserves degrees, products and the group law.

Sheets over $O$ form a transitive $\Gamma$-set with stabilizer $L_O\Z$, the image of the fundamental group of the cylinder. The generator $D_{L_O}$ traverses its boundary once backwards. This accounts for the change $-m_O$. A common change for every sheet is additive in $g$ and hence is $-\kappa(g)$ for a homomorphism as stated. Conversely choose degrees on one representative sheet per orbit and extend by the rule $g_{D_g b}(s-g)=g_b(s)-\kappa(g)$. The stabilizer calculation gives independence of the choice of $g$.
\end{proof}

The construction assigns lines to the separate points of the discrete fiber. It does not require those lines to extend as one shifted constant line on a connected thimble.

To get this grading by shifting whole objects one needs a single degree $H(v)$ at the two points of every $P_v^-$. The degree of a morphism $v\to w$ then changes by $H(w)-H(v)$, choosing the sign of the shift parameters accordingly.

Let $G^\vee$ denote the graph with the same vertices as $G$ and all its edges reversed. Use the bijection in Lemma~\ref{bands} to identify its arrows with the outward intervals. For a walk $c$ in this graph, allowed to traverse edges backwards, put
\[
       N(c)=\sum_{e\ \mathrm{in}\ c}\epsilon_e,\qquad
       P(c)=\sum_{e\ \mathrm{in}\ c}\epsilon_e\,\ell(e),
\]
where $\epsilon_e$ is $1$ in the arrow direction and $-1$ otherwise, and $\ell(\bar a)=\ell(a)$. Count every traversal separately. Along the walk the primitive rises by $P(c)$. For a closed walk $P(c)$ belongs to $\Gamma$. No restriction on products is imposed in these two sums.

\begin{theorem}\label{height}
The grading on $\V$ is obtained by shifting the objects of the degree-zero model for $-\alpha$ on the period cover if and only if
\begin{equation}\label{shifts}
              P(c)=0\quad\Longrightarrow\quad N(c)=0
                 \qquad\text{for every closed walk }c.
\end{equation}
Equivalently $N(c)=\kappa(P(c))$ on closed walks for a homomorphism $\kappa:\Gamma\to\Z$. In that case the shift function is unique up to an additive constant and $H(D_gv)=H(v)-\kappa(g)$.

In the normalized logarithmic case let $d$ be the degree of $f$. The criterion is equivalent to $k=2M/d$ being an integer and the existence of real $b_i$ such that for each outward arrow $e:i\to j$
\begin{equation}\label{pot}
                      b_j-b_i=1-k\ell(e).
\end{equation}
Then $\kappa(g)=kg$ and $d$ is even.
\end{theorem}
\begin{proof}
The graph of lifted outward arrows is connected since $G$ is a deformation retract and the period cover is connected. A shift must satisfy $H(w)-H(v)=1$ on each outward arrow $v\to w$. A closed walk based at the projection of $v$ ends upstairs at $D_{-P(c)}v$, so \eqref{shifts} is necessary. Conversely, fix a base lift and assign to any other lift the signed number of steps of a walk from the base lift. Any two choices differ by a zero-period closed walk. This defines $H$ and proves uniqueness up to a constant. Both $P$ and $N$ are homomorphisms on graph cycles and the image of $P$ is $\Gamma$. Thus the kernel condition is equivalent to the factorization, and the deck formula follows. In terms of a cycle basis this asks that every integral relation among the signed periods also hold among the signed step counts.

Suppose now $\Gamma=\Z$ and $f$ is normalized as above. Write $\kappa(g)=kg$. Sum the closed walks going around the outer circles once. Their total step count is $2M$ and their total period is $d$, so $k=2M/d$. The quantity $H(v)-ks(v)$ is constant on each deck orbit and defines $b_{i(v)}$. Taking differences gives \eqref{pot}. Conversely summing the equations with signs around every closed walk gives the required factorization. Thus one can solve first along a spanning tree and check the remaining edges.

For the parity assertion use the $d$ sheets over the upper half-plane of $W$. For a fixed sheet $a$ consider the ordered set of $s$ such that $a\in P_s$. It is nonempty since every inner circle has a foot, and is unbounded in both directions by periodicity of the sheet permutation. Consecutive occurrences are joined in increasing order by a reversed elementary arrow. Thus the integral heights on this set take each integer exactly once. At any one height every sheet occurs once and every critical lift uses two different sheets. Consequently the branch pairs at that height partition the $d$ sheets into pairs.
\end{proof}

Any failure of the shift criterion is already visible on a finite convex set. In fact if every closed walk of period zero had signed step count zero, the construction of $H$ by path integration would work. Otherwise a period-zero walk with nonzero signed step count lifts to a finite closed walk contradicting the equations for $H$. Apply Lemma~\ref{finitewalk} to its finite set of vertices.

When shifts exist their change under deck translation is uniform. Thus the degrees of maps are invariant, even though the individual shifts cannot be chosen periodic. Theorem~D uses the mixed grading directly and applies whether or not Theorem~\ref{height} allows object shifts. The criterion concerns the given labeled objects only. It makes no assertion about equivalences using other collections of complexes.

The shift criterion has a direct solution for every double cover in \eqref{hyp}. Order all critical lifts increasingly as $(s_r)_{r\in\Z}$. Both sheets occur at each lift, so all reversed arrows go from $s_r$ to $s_{r+1}$. The choice $H(s_r)=r$ gives $H(s_r+1)=H(s_r)+m$, as predicted by Theorem~\ref{height}.

\begin{figure}[ht]
\centering
\begin{tikzpicture}[>=Stealth]
\node[circle,draw=ink,minimum size=10mm] (s) at (0,0) {$-1$};
\node[circle,draw=ink,minimum size=10mm] (m) at (3.4,0) {$-\tfrac12$};
\node[circle,draw=ink,minimum size=10mm] (t) at (6.8,0) {$0$};
\draw[sea,very thick,->] (s) to[bend left=35] node[above] {$\bar u$} (t);
\draw[rust,very thick,->] (s) -- node[above] {$\bar b$} (m);
\draw[rust,very thick,->] (m) -- node[above] {$\bar a$} (t);
\draw[gray!55] (7.85,-.62)--(7.85,1.64);
\node[anchor=west,sea] at (8.15,1.04) {$H(0)-H(-1)=1$};
\node[anchor=west,rust] at (8.15,0) {$H(0)-H(-1)=2$};
\end{tikzpicture}
\caption{Three lifts in the reversed cubic quiver, labeled by $W$. Every arrow has degree one. The lower two arrows impose two degree changes even though $\bar a\bar b=0$.}
\label{fig:shift}
\end{figure}
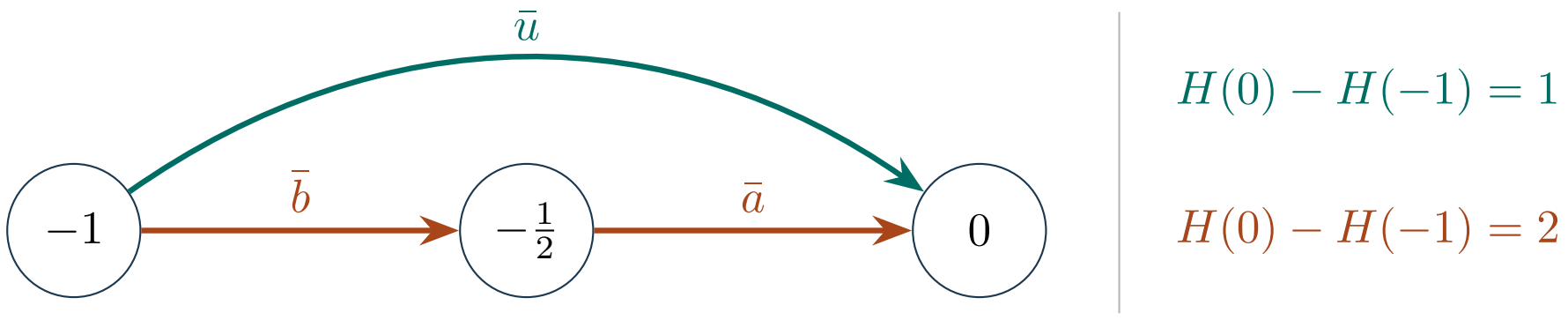

The cubic cover of Section~\ref{sec:cubic} behaves differently. In the dual the permitted cycle visits alternately a reversed loop and a reversed connecting arrow. Its four elementary intervals go once around the unique outer component, of covering degree three. The loop and the broken path already obstruct a grading by shifts. In the reversed quiver the lift of $\bar u$ goes from $-1$ to $0$ and requires a shift difference of one. The lifts of $\bar b,\bar a$ run from $-1$ through $-1/2$ to $0$ and require a total difference of two. Their product is zero in $\V$. The two conditions on their individual degrees still apply. Thus even this three-object block exhibits the obstruction, as shown in Figure~\ref{fig:shift}.

Integrality of $2M/d$ alone would miss some obstructions. For instance, choose three distinct unit branch values, trivial inner monodromy on three sheets and successive branch transpositions $(12),(12),(23)$ in clockwise order. These data are realized by gluing three copies of the cylinder slit from the branch values towards infinity, interchanging the banks on the specified pair of sheets and filling the endpoints in square-root charts. Transitivity gives connectedness and the inner ends have degree one. Here $2M/d=2$, yet the third inner sheet meets just one branch point in each turn. The reversed loop from that sheet has $N=P=1$, contrary to $N=2P$. In contrast, on the outer side the permutation is $(23)$. The fixed sheet encounters the first two cuts and the other cycle accounts for the four remaining feet. Thus $(d_O,m_O)$ takes the values $(1,2)$ and $(2,4)$. Proposition~\ref{gradpairs} permits a uniform deck change of $-2$ for the separate point degrees even though whole-object shifts fail.

\subsection{The one-form problem}\label{sec:oneform}
Doan and Rezchikov ask for a symplectic construction and a complex Morse theory model of the Fukaya--Seidel category of a closed holomorphic one-form \cite[Problem B.2]{DR}. Under \eqref{relative}, Theorem~A identifies the generators obtained by transport on the period cover with those obtained by separating wrapped morphisms on $X$ according to their endpoint lifts. Both descriptions retain the sheet on which a trajectory approaches a zero.

The two chains in Figure~\ref{fig:first} are selected by approaching the critical line from above (Proposition~\ref{refpoint}). The cubic cover of Section~\ref{sec:cubic} shows why the choice of sheet must be retained even for a single interval.

The relation with \cite[\S9.2, Definition 9.2]{Li} can be made explicit at the level of the equation. Replace the invariant differential on the elliptic base by $\eta_0=\dd z/(2\pi i z)$ on $\C^*$. A descending elementary trajectory $\gamma$ has
\[
      Z_\gamma=\int_\gamma f^*\eta_0=-\ell(\gamma),\qquad
      \zeta_\gamma=-\overline{Z_\gamma}/|Z_\gamma|=1 .
\]
This phase gives the negative gradient equation of Section~\ref{sec:graph}. In Section~\ref{sec:cubic}, $Z_u=Z_{ba}=-1$ and the projections agree up to parametrization. Excluding intermediate branch values from the projected open edge, as in \cite[\S9.2]{Li}, would discard the unbroken generator $u$.

For the polygon tensors of \cite{KKS}, the triangle product in \eqref{labels} illustrates the role of sheet labels. The coefficient is one when the labels agree and zero otherwise. For four ordered lifts the two contractions agree. On suspensions $z_i=sx_i$ of degree-zero arrows this gives
\[
        b_2(b_2(z_3,z_2),z_1)-b_2(z_3,b_2(z_2,z_1))=0 .
\]
A disk with two mixed corners gives the additional pairing \eqref{delta}. In Section~\ref{parallel} multiplication by a third soliton distinguishes two parallel solitons of equal charge.

In the cobar construction of \cite[Appendix D]{KM}, the intermediate objects in a word correspond here to a list of lifts as in \eqref{barends}. The differential is dual to composition of adjacent factors. The mixed quadrilateral and its rotation realize the elementary dual functionals by thimbles. For fixed endpoint lifts there are only finitely many lists. Theorem~D explains why the reverse map gives the completion in Theorem~C when one allows all terminal translates in the dual. This comparison uses the grading of the reversed arrows in Theorem~B. An identification with operations defined by counts of physical webs remains open.

\end{document}